\documentclass[a4paper, 12pt, one column, aas_macros]{amsart}
\usepackage[english]{babel}
\usepackage[english]{babel}
\usepackage{graphicx}
\usepackage[latin1]{inputenc}
\usepackage{amsmath,amssymb,hyperref,srcltx,mathtools}
\usepackage{amsfonts}%
\usepackage[dvips]{geometry}
\usepackage[normalem]{ulem}
\usepackage{tikz-cd}
\usepackage[shortlabels]{enumitem} 

\newcommand{\Oc}{\mbox{${\mathcal O}$}}
\newcommand{\Oh}{\mbox{$\hat{\mathcal O}$}}
\newcommand{\diff}[2]{\mbox{{\rm Diff}{${\,}_{#1}({\mathbb C}^{#2},0)$}}}
\newcommand{\diffh}[2]{\mbox{$\widehat{\rm Diff}{{}_{#1}({\mathbb C}^{#2},0)}$}}

\newtheorem{pro}{Proposition}

\newtheorem{cor}{Corollary}
\newtheorem{rem}{Remark}

\DeclareMathOperator{\fix}{Fix}

\usepackage{xwatermark}
\usepackage{xcolor}

\newtheorem{lemma}{Lemma}

\newtheorem{thm}{Theorem}
\newtheorem*{theorem*}{Theorem}

\newtheorem*{main theorem*}{Fixed Point Curve Theorem}
\newtheorem*{P-D*}{Poincar\'{e}-Dulac normal form}
\newtheorem*{hsmtb*}{Holomorphic Stable Manifold Theorem for Diffeomorphisms}
\newtheorem*{sierpinski*}{Sierpi\'nski Theorem}
\newtheorem*{hsmtv*}{Holomorphic Stable Manifold Theorem for Vector Fields}
\newtheorem{example}{Example}

\theoremstyle{remark}
\newtheorem{defi}{Definition}

\newcommand{\C}{\mathbb{C}}

\newcommand{\F}{\mathcal{F}}
\newcommand{\R}{\mathbb{R}}
\newcommand{\Z}{\mathbb{Z}}
\newcommand{\N}{\mathbb{N}}
\newcommand{\Q}{\mathbb{Q}}

\newcommand{\nn}{\mathbb{N}}  
\newcommand{\zz}{\mathbb{Z}}

\newcommand{\mm}{\mathfrak{m}}
\newcommand{\fg}[1]{{\mathfrak T}_{#1} }
\newcommand{\tl}[1]{{\mathcal T}_{#1} }
\newcommand{\fl}{\mathrm{Fl}(\mathbb{C}^{n})}
\newcommand{\gl}{\mathrm{GL}(n, \mathbb{C})}
\newcommand{\la}[1]{{\mathcal L}_{#1} }
\newcommand{\pa}[1]{{\mathcal P}_{#1} }

\newcommand{\spec}{\mathrm{spec}}
\newcommand{\id}{\mathrm{id}}
\title{Global stability of compact leaves of holomorphic foliations}

\author{Javier Rib\'{o}n}
\address{Instituto de Matem\'{a}tica e Estat\'\i stica \\
Universidade Federal Fluminense\\
Campus do Gragoat\'a\\
Rua Marcos Valdemar de Freitas Reis s/n, 24210\,-\,201 Niter\'{o}i, Rio de Janeiro - Brasil }

\email{jribon@id.uff.br}
 
\thanks{MSC-class. Primary: 32M25, 34M45, 37F75; Secondary: 34C45, 37C85, 37C25, 32H50} 
\begin{document}

\begin{abstract}
   Consider a codimension $2$ holomorphic foliation $\F$ in a complex manifold $M$ whose leaves are compact sets. 
   We show that there exists a $\F$-invariant compact analytic subset $V$ of $M$
   of codimension at most $1$ such that the restriction $\F_{V}$ is stable, i.e. every leaf has a
   neighborhood base of invariant sets. This a positive result in the study of the periodic orbit conjecture since its  thesis 
   is satisfied for the non-trivial $\F$-invariant compact analytic set $V$.
   
   Moreover, we describe the set of compact leaves of a regular holomorphic foliation in a compact K\"{a}hler manifold
   for any codimension.
   It is a countable union $\cup V_j$ of compact analytic sets such that $\F_{V_j}$ is stable for any of them.
   We show stronger results for closed leaves foliations and in particular for compact foliations.
   
   The main concept introduced in the paper is the torsion locus of a compact leaf $\la{}$. It is a semi-local concept that we globalize
   by studying its dependence with respect to the base leaf $\la{}$ and its variation along continuous families. 
\end{abstract}
\maketitle
\tableofcontents

\section{Introduction}
\label{sec:introduction}
The main result of this paper is the following theorem that is related to the periodic orbit conjecture. 
 \begin{thm}
      \label{thm:main}
      Let $\mathcal{F}$ be a holomorphic compact foliation of codimension $2$ in a manifold $M$.
      Then there exists a $\mathcal{F}$-invariant compact analytic set $V$ of codimension at most $1$ 
      such the restriction $\F_{V}$ of $\F$ to $V$ is stable. 
      Moreover, all leaves of $\mathcal{F}$ in $V$ have zero Euler characteristic if 
      there is a non-stable leaf of $\F$. 
      Given a connected component $C$ of the bad set of $\F$, we can choose $V \subset C$.
 \end{thm}  
The conjecture says that a compact foliation $\F$ (Definition \ref{def:compact}), i.e. a foliation defined in a compact manifold, such 
that all its leaves are compact sets, satisfies that all its leaves are stable (Definition \ref{def:stable}), i.e. 
any leaf in $M$ has a neighborhood system of $\F$-invariant sets.  
We say that a foliation is stable if all its leaves are stable. 
The conjecture is equivalent to the holonomy groups of the leaves of $\F$ being finite. Up to consider any Riemannian metric on $M$,
it is also equivalent to the volume of the leaves of $\F$ being uniformly bounded by above. 
The conjecture is due to Reeb who proved it for (real) codimension $1$ foliations \cite{Wu-Reeb}.
It is known to be true for (real) codimension $2$ foliations \cite{Vogt:cod2, Edwards-Millet-Sullivan}. 
On the other hand there are several counterexamples, the first one was presented by Sullivan for a compact
foliation of codimension $4$ \cite{Sullivan:periodic}. Moreover, there are real analytic counterexamples by Thurston 
in codimension $4$ (cf. \cite{Sullivan:periodic}) and for any codimension greater than $2$ by Epstein and Vogt 
\cite{Epstein-Vogt:counterexample_dim_3}.
The conjecture holds in the holomorphic setting for K\"{a}hler manifolds \cite[Edwards-Millet-Sullivan]{Edwards-Millet-Sullivan}. 
It is not know whether or not it holds in the general holomorphic case.

Getting back to Theorem \ref{thm:main}, the theorem says that the conjecture is true for the compact analytic subvariety $V$
whose dimension is strictly bigger than $\dim (\F)$.  So, it is a positive result in intermediate dimension since 
the conjecture is equivalent to show that we can choose $V=M$. Moreover, if $\F$ is a counterexample to the conjecture
then $V$ consists of leaves with vanishing Euler characteristic.

We can present stronger results in the K\"{a}hler case for any codimension. We provide a structure theorem for 
the set $\mathfrak{C}_{\F}$, consisting of all compact leaves of $\F$. 
 \begin{thm}
    \label{thm:global_torsion}
    Let $\F$ be a regular holomorphic foliation defined in
    a compact K\"{a}hler manifold $M$.  Then $\mathfrak{C}_{\F}$
    is a countable union $\cup_{j \in J} V_j$ of $\F$-invariant compact analytic sets
    such that $\F_{V_j}$ is stable for any $j \in J$. 
\end{thm}
 Theorem \ref{thm:global_torsion} is a local to global rigidity 
K\"{a}hler result in the same spirit of a result of Pereira: if there is a stable leaf  
then the foliation is stable \cite{Pereira:stability}.  
Here the global nature of  stability is manifested 
in the compact analytic sets $V_j$ for $j \in J$. 
 The result relies on pasting semi-local data, 
 the  so called torsion loci (Definition \ref{def:stable}) that were introduced in 
 \cite{JR:stability_closed_leaves}.
 The torsion locus of a compact leaf $\la{}$ of $\F$ is the maximal invariant germ of analytic set $\fg{\la{}}$ defined in 
 a neighborhood of $\la{}$ such that the holonomy group of $\la{}$ in $\fg{\la{}}$ is finite
 (Definition \ref{def:torsion_locus} and Remarks \ref{rem:torsion_is_stable} and \ref{rem:tor_is_max}).
 It is non-trivial for holomorphic compact foliations or, 
 more generally, for closed leaves foliations  $(\F, \la{})$ \cite[Theorem 1]{JR:stability_closed_leaves}.
We say that $(\F, \la{})$ is a closed leaves foliation if there exists an open neighborhood $U$ of $\la{}$
such that the restriction $\F_{U}$ of $\F$ to $U$ satisfies that all its leaves are closed subsets of $U$
(Definition \ref{def:closed_leaves}).  
Let us remark that  the torsion locus $\fg{\la{}}$ is constructed by profiting
of the analogous concept 
for finitely generated subgroups of germs of complex analytic diffeomorphisms \cite{JR:stability_closed_leaves}.

 We paste semi-local torsion loci $\fg{\la{}}$ to obtain global objects: namely irreducible global torsion loci $W$,
 global torsion loci $\tl{\la{}}$ and  path-torsion loci $\pa{\la{}}$ (cf. Definitions 
 \ref{def:irr_tor_locus}, \ref{def:tor_locus} and  \ref{def:pl} respectively).
 By construction, all these objects are $\F$-invariant and contained in $\mathfrak{C}_{\F}$.
 These are the type of sets in the decomposition in 
 Theorem \ref{thm:global_torsion}, where we can  
 suppose that $V_j$ is a global torsion locus $\tl{\la{j}}$ for any $j \in J$
 (Proposition \ref{pro:global_torsion}).

 In order to justify this pasting method, we describe the dependence of $\fg{\la{}}$ with respect to a leaf $\la{} \subset W$.  
 We show that the torsion locus of a leaf, or equivalently the torsion locus of the holonomy group of the leaf, 
 is lower semicontinuous (Proposition \ref{pro:lower}). Moreover, we introduce two stronger notions of continuity of
 the torsion locus (cf. Propositions \ref{pro:cont_dif} and \ref{pro:contg0}) that hold for closed leaves foliations.
 
 Once the continuity results justify the definition of global torsion loci $W$, we need to control
 the variation of the geometrical properties of the leaves in $W$ to avoid possible degenerations and thus 
 obtaining that $W$ is a compact analytic set. This control is natural in problems related to the periodic orbit conjecture, 
 for instance, its counterexamples possess continuous families of compact 
 leaves in which the leaf volume is unbounded by the moving leaf lemma \cite{Edwards-Millet-Sullivan}.
 
 There are two types of geometric control, namely discrete and continuous.  
 The former one deals with the changes in leaves (volume, Euler characteristic...) that happen abruptly at specific leaves. 
 An example is a compact leaf $\la{}$ whose holonomy group $\mathcal{H}_{\la{}}$ is non-trivial and finite, since the generic leaf in a 
 neighborhood of $\la{}$ has volume approximatively $|\mathcal{H}_{\la{}}| \mathrm{vol} (\la{})$.
 We also need to control the continuous variation of leaves in a family $V$, for instance it could be possible that the 
 leaf volume would be continuous but yet unbounded in $V$. 

A fundamental idea behind the main results in this paper is that {\it discrete control is automatic for closed leaves foliations}.
  This concept is well illustrated in  Theorem \ref{thm:global_torsion}.
Given an irreducible global torsion locus $W$, 
  the proof of Theorem \ref{thm:global_torsion} depends on needing just
  continuous control because we can assume $W$ irreducible and  
  the continuous control is provided by the K\"{a}hler condition.
  In particular, we can improve Theorem \ref{thm:global_torsion} for closed leaves foliations.
  \begin{thm}
    \label{thm:global_torsion_cl} 
     Let $\mathcal{L}$ be a compact leaf of a
    regular holomorphic foliation $\mathcal{F}$ in
    a compact K\"{a}hler manifold $M$. Suppose that $(\mathcal{F}, \la{})$ is a closed leaves foliation.
    Then $\tl{\la{}}$ is a $\F$-invariant compact analytic set such that $\F_{\tl{\la{}}}$ is stable,
    $\dim (\tl{\la{}}) > \dim (\mathcal{F})$ and $\tl{\la{}}$ intersects finitely many irreducible global torsion loci of $\mathcal{F}$.
\end{thm}
Theorem \ref{thm:global_torsion_cl}  is a corollary of Theorem \ref{thm:global_torsion}
  that uses that if $(\F, \la{})$ has closed leaves, there is an irreducible global torsion locus $W$ containing 
  $\la{}$ with $\dim(W) > \dim (\F)$ (Proposition \ref{pro:closed}).
  
 Moreover, we obtain a stronger analytic structure for $\mathfrak{C}_{\F}$ if 
$(\mathcal{F}, \la{})$  is a closed leaves foliation for any compact leaf $\la{}$.
 \begin{thm} 
    \label{thm:global_torsion_cl2}
    Let $\F$ be a regular holomorphic foliation in a compact K\"{a}hler manifold $M$. 
    Suppose that  $(\F, \la{})$ is a closed leaves foliation for any compact leaf $\la{}$. 
    Then $\mathfrak{C}_{\F}$ is a countable  pairwise disjoint union $\coprod_{j \in J} \pa{\la{j}}$
    of path-torsion loci. Moreover, $\pa{\la{j}}$ is a path-connected component of $\mathfrak{C}_{\F}$
    that is a compact analytic set such that that $\F_{\pa{\la{j}}}$ is stable, $\dim (\pa{\la{j}}) > \dim (\F)$
    and $\pa{\la{j}}$ is a finite union of irreducible global torsion loci for any $j \in J$.  
\end{thm}

  Theorem \ref{thm:global_torsion_cl2} requires of discrete control since a path-connected component of 
  $\mathfrak{C}_{\F}$ can contain, a priori, infinitely many irreducible global torsion loci.
  Anyway, the strongest type of continuity of  torsion loci (Proposition \ref{pro:contg0})
  holds if $(\F, \la{})$ is a closed leaves foliation for any compact leaf $\la{}$ and, as a consequence,  we can see
  that any connected component of  $\mathfrak{C}_{\F}$ contains finitely many 
  irreducible global torsion loci.

   In the setting of Theorem \ref{thm:main}, the compact analytic set $V$ provided by the theorem is an obstruction to continuous control
  that appears for any potential holomorphic counterexample to the periodic orbit conjecture 
  in codimension $2$. 
  
   We present the properties of continuity of torsion loci of groups of germs of complex analytic diffeomorphisms 
  in section \ref{sec:cont_tor}. Torsion loci of leaves are introduced in section \ref{sec:tor_leaves}, together with their
  globalization through analytic continuation. Section \ref{sec:cont_hol} contains the specific results behind our assertion that 
  discrete control is automatic in the holomorphic setting. The last three sections provide the applications of the techniques of the 
  paper to the K\"{a}hler setting (section \ref{sec:kahler}), closed leaves foliations (section \ref{sec:closed_leaves}) and 
  compact foliations (section \ref{sec:compact}).

\section{Continuity of the torsion locus of a group}
\label{sec:cont_tor}
The torsion locus of a finitely generated subgroup $G$ of the group $\diff{}{n}$ of 
germs of complex analytic diffeomorphisms is key 
to study closed leaves or compact foliations via the holonomy representation. 
First, we introduce the main definitions and concepts.

\subsection{Zariski-closure of a group of local biholomorphisms}
Let us consider the Zariski-closure of a group of germs of complex analytic diffeomorphisms since this allows to interpret it 
as an algebraic matrix group or at least as an inverse limit of algebraic matrix groups.
The Zariski-closure is contained in the group of formal diffeomorphisms that we define next. 
\begin{defi}
    We denote by $\Oh_{n}$ the local ring $\C[[z_1, \hdots, z_n]]$ of complex power series in $n$ variables centered at ${\bf 0}$ and 
    by $\Oc_{n}$ its subring  $\C \{ z_1, \hdots, z_n \}$ of convergent power series. We denote by $\hat{\mathfrak{m}}_n$ and $\mathfrak{m}_n$ 
    the maximal ideals of $\Oh_{n}$ and $\Oc_{n}$ respectively.
\end{defi}
\begin{defi}
    Consider an expression
    \[ \phi = \left( \sum a_{{\bf j};1} {\bf z}^{{\bf j}},  \hdots, \sum a_{{\bf j};n} {\bf z}^{{\bf j}} \right) 
    \in \hat{\mathfrak{m}}_n \times \hdots \times \hat{\mathfrak{m}}_n, \]
    where the sums are considered over multi-indexes ${\bf j} = (j_1, \hdots, j_n) \in \Z_{\geq 0}^{n}$, with 
    $|{\bf j}| :=j_1 + \hdots + j_n \geq 1$, and ${\bf z}^{{\bf j}} = z_{1}^{j_1} \hdots z_{n}^{j_n}$.
    We denote by
    \[ D_{{\bf 0}} \phi =  \left( \sum_{|{\bf j}|=1} a_{{\bf j};1} {\bf z}^{{\bf j}},  \hdots,  \sum_{|{\bf j}|=1} a_{{\bf j};n} {\bf z}^{{\bf j}} \right) \]
    its linear part at ${\bf 0}$.
    We say that $\phi \in \hat{\mathfrak{m}}_n \times \hdots \times \hat{\mathfrak{m}}_n$ is a formal diffeomorphism if 
    $D_{{\bf 0}} \phi \in \gl$. We denote by $\diffh{}{n}$ the set of formal diffeomorphisms. 
    We define $\diff{}{n} = \diffh{}{n} \cap (\mathfrak{m}_n)^{n}$.
\end{defi}
\begin{rem}
    The set $\diff{}{n}$ coincides with the group of germs of complex analytic diffeomorphisms defined in a neighborhood of ${\bf 0}$
    in $\C^{n}$ by the inverse function theorem. 
\end{rem}
\begin{defi}
    Given $G < \diffh{}{n}$, we define the linear part $D_{{\bf 0}} G$ of $G$ at ${\bf 0}$ as 
    the subgroup $\{ D_{{\bf 0}} \phi: \phi \in G \}$ of $\gl$.
\end{defi}
\begin{rem}
    \label{rem:diffh_group}
    Let $\phi, \psi \in \diffh{}{n}$. Given $k \in \N$, there exist $\phi', \psi' \in \diff{}{n}$ such that 
    $\phi - \phi'$ and $\psi - \psi'$ belong to  $\mathfrak{m}_{n}^{k} \times \hdots \times \mathfrak{m}_{n}^{k}$. 
    The composition $\phi' \circ \psi'$ depends on the choice of $\phi'$ and $\psi'$ but it is well-defined modulo 
    $\mathfrak{m}_{n}^{k} \times \hdots \times \mathfrak{m}_{n}^{k}$. So, by varying $k \in \nn$, we define $\phi \circ \psi \in \diffh{}{n}$. 
    Analogously, we define $\phi^{-1} \in \diffh{}{n}$ and $f \circ \phi$ for $f \in \Oh_{n}$. 
    We obtain that $\diffh{}{n}$ is a group for the composition.
\end{rem}
    Following the same idea as in Remark \ref{rem:diffh_group}, we define $\overline{G}$ as an inverse limit of algebraic matrix groups.
\begin{defi}
    Given $\phi \in \diffh{}{n}$ and $k \in \nn$, we can define $\phi_k \in \mathrm{GL} (\hat{\mathfrak{m}}_{n}/ \hat{\mathfrak{m}}_{n}^{k+1})$
    by $\phi_k (f + \hat{\mathfrak{m}}_{n}^{k+1}) = f \circ \phi + \hat{\mathfrak{m}}_{n}^{k+1}$. We define $G_k = \{ \phi_k : \phi \in G\}$
    and its Zariski-closure $\overline{G_k}$ in $\mathrm{GL} (\hat{\mathfrak{m}}_{n}/ \hat{\mathfrak{m}}_{n}^{k+1})$ for $k \in \nn$.
\end{defi}
\begin{rem}
    The group of automorphisms of  the $\C$-algebra $\hat{\mathfrak{m}}_{n}/ \hat{\mathfrak{m}}_{n}^{k+1}$ is equal to 
    $\{ \phi_k : \phi \in \diff{}{n} \}$ for $k \in \nn$ \cite[Lemma 2.1]{JR:solvable25}. Since it is an algebraic matrix subgroup, it follows that 
    $\overline{G_k}$ is a subgroup of $\{ \phi_k : \phi \in \diff{}{n} \}$ for $G < \diffh{}{n}$ and $k \in \nn$.
\end{rem}
\begin{defi}
    Given $G < \diffh{}{n}$, we define the Zariski-closure $\overline{G}$ of $G$ as the inverse limit $\varprojlim \overline{G_k}$. 
    In other words, we have
    \[ \overline{G} = \{ \phi \in \diffh{}{n} : \phi_k \in  \overline{G_k} \} . \]
    We define the connected component of identity of $\overline{G}$ as 
     \[ \overline{G}_0 = \{ \phi \in \diffh{}{n} : \phi_k \in  (\overline{G_k})_0 \} , \]
     where $(\overline{G_k})_0$ is the connected component of identity of the algebraic group $\overline{G_k}$ for $k \in \nn$. 
\end{defi}
\begin{defi}
    We say that $G < \diffh{}{n}$ is {\it Zariski-closed} or {\it pro-algebraic} if $\overline{G} = G$.
\end{defi}
\begin{rem}
    Given $G < \diffh{}{n}$, we have $G \subset  \overline{G} = \overline{\overline{G}}$ \cite[Remark 2.6]{JR:finite}. 
    Thus  $\overline{G}$ is pro-algebraic and is called the Zariski-closure of $G$.
\end{rem}

\begin{defi}
    \label{def:g0}
    Given $G < \diffh{}{n}$, we define $G_0 = \overline{G}_0 \cap G$. We say that $G_0$ is the 
    {\it connected component of} $\id$ of $G$.
\end{defi}
\begin{rem}
    \label{rem:g0}
    The group $\overline{G}_0$ is a Zariski-closed finite index normal subgroup of $\overline{G}$ such that
    \[ \overline{G}_0 = \{ \phi \in \overline{G} : D_{\bf 0} \phi \in {(\overline{D_{\bf 0} G})}_{0} \} \]
    \cite[Proposition 2.3 and Remark 2.9]{JR:solvable25}, 
    where we consider the Zariski-closure of $D_{\bf 0} G$ in $\gl$ and its connected component
    of identity. In particular, $G_0$ is a finite
    index normal subgroup of $G$.
     Moreover, the map
    \[ \begin{array}{ccc}
    \overline{G}/\overline{G}_0 & \to & \overline{D_{\bf 0} G} / {(\overline{D_{\bf 0} G})}_{0} \\
    \phi + \overline{G}_0 & \mapsto & D_{\bf 0} \phi + {(\overline{D_{\bf 0} G})}_{0} 
    \end{array}
     \]
    is an isomorphism of groups (cf.  \cite[Lemma 2.5]{JR:solvable25} for the surjectivity).
\end{rem}
   The next remark makes clear that the Zariski closure of a group $G$ and one of its finite index normal subgroups $H$
   are very similar and in particular $\overline{G} = \langle G, \overline{H} \rangle$.  
\begin{rem}
    \label{rem:fin_ord_sub}
    \cite[Lemmas 2.1,  2.4]{JR:finite}
    Let $G < \diffh{}{n}$.
    Let $H$ be a finite index  subgroup of $G$. Then $\overline{H}$ contains $\overline{G}_0$. 
    Moreover, if $H \lhd G$ then $\overline{H} \lhd \overline{G}$ and
    the natural map $G \to \overline{G}/\overline{H}$ is surjective. 
    In particular, we get  $|\overline{G}: \overline{H}| \leq |G:H| < \infty$.   
\end{rem}
\begin{rem}
    \label{rem:zar_con}
    Let $G < \diffh{}{n}$. Since $G_0 < \overline{G}_0$, the Zariski-closure $\overline{G_0}$ of $G_0$
    satisfies $\overline{G_0} < \overline{\overline{G}_0} = \overline{G}_0$ by Remark \ref{rem:g0}.
    Moreover, since $G_0$ is a finite index subgroup of $G$, it follows that 
    $\overline{G}_0 < \overline{G_0}$ by Remark \ref{rem:fin_ord_sub}. 
    Thus, $\overline{G_0} = \overline{G}_0$ holds. Notice that the natural map 
    $G \to \overline{G}/\overline{G}_0$ is surjective by Remark \ref{rem:fin_ord_sub} and 
    as a consequence  $G/G_0 \to \overline{G}/\overline{G}_0$ is an isomorphism of groups. 
    An analogous, but simpler result, is that the natural map 
    $D_{\bf 0} G / {(D_{\bf 0} G)}_0 \to \overline{D_{\bf 0} G}/  {(\overline{D_{\bf 0} G})}_{0}$ 
    is also an isomorphism of groups. These properties, together with Remark \ref{rem:g0}, imply
    \[ |G: G_0| = |\overline{G}:\overline{G}_0| =  |\overline{D_{\bf 0} G} : {(\overline{D_{\bf 0} G})}_{0}| =
    |D_{\bf 0} G : {(D_{\bf 0} G)}_{0}|.  \] 
    In particular $G$ is connected, i.e. $G=G_0$, if and only if $D_{\bf 0} G$ is Zariski-connected.
\end{rem}
Closed leaves foliations have virtually solvable holonomy groups (Proposition \ref{pro:closed}) and hence 
it is natural to consider the behavior of such a property with respect to the Zariski-closure.
\begin{rem} 
    \label{rem:der_length}
    \cite[Lemmas 2.5 and 2.6]{JR:finite}
    Let $G < \diffh{}{n}$. Then $G$ is (virtually) solvable if and only if $\overline{G}$ is (virtually) solvable.
    Moreover, $G$ is virtually solvable if and only if ${G}_0$ (or equivalently its Zariski-closure $\overline{G}_0$) is solvable.
\end{rem}

\subsection{Introduction to the torsion locus}
The torsion locus of a subgroup $G$ of $\diffh{}{n}$ was introduced in \cite{JR:stability_closed_leaves}. 
It is the maximal $G$-invariant formal  variety in which all elements of $G$ act by finite orbits \cite[Proposition 5]{JR:stability_closed_leaves}. 
We remind the reader the definition. First, we consider the cyclic case. 
\begin{defi}
	Given $\phi \in \diffh{}{n}$, we define the {\it embeddability index} of $\phi$ as 
	$\mm (\phi) = |\langle\phi \rangle : {\langle\phi \rangle}_0|$. 
	Alternatively, we could define $\mm (\phi) = |\overline{\langle D_{\bf 0} \phi \rangle} : \overline{\langle D_{0} \phi \rangle}_0|$
	by Remark \ref{rem:zar_con}.
\end{defi}
\begin{rem}
	\label{rem:emb:ind} \cite[Remark 4.10]{LRSV:stable}
	$\mm (\phi)$ depends just on $\spec ( D_{\bf 0} \phi)$.
	It satisfies $\mm (\phi^{k}) = \mm(\phi)/gcd(\mm(\phi),k)$ for any $k \in \Z$.
	We have $\overline{\langle \phi^{k} \rangle} = \overline{\langle \phi^{\mm (\phi)} \rangle} = \overline{\langle \phi \rangle}_{0}$
	for any $k \in \mm(\phi) \Z^{*}$. 
\end{rem} 
\begin{defi}
        Given $G < \diffh{}{n}$, we define $\fix (G)$ as the formal variety associated to the ideal 
        generated by $\{ f \circ \phi - f  : f \in \Oh_{n}\}$ in $\Oh_{n}$. If $G < \diff{}{n}$, this corresponds to 
        the germ of analytic set $\cap_{\phi \in G} \fix (\phi)$ at ${\bf 0}$, where $\fix (\phi)$ is the fixed
        point set of $\phi$.
\end{defi}
\begin{rem}
        \label{rem:fi}
        Let $I$ be an ideal of $\Oh_{n}$. The group 
        \[ \mathcal{F}_{I} = \{ \phi \in \diff{}{n} : f \circ \phi - f \in I \ \forall f \in \Oh_{n} \} \]
        is Zariski-closed \cite[Proposition 2]{JR:stability_closed_leaves}.
        This implies $\fix (G) = \fix (\overline{G})$ for any subgroup $G$ of $\diffh{}{n}$.
        This property and Remark \ref{rem:emb:ind} provide
        $\fix (\phi^{k})  = \fix (\phi^{\mm (\phi)})$ for all $\phi \in \diffh{}{n}$ and $k \in \mm(\phi) \Z^{*}$.
\end{rem}
        Since $\fix (\phi^{k}) \subset \fix (\phi^{\mm (\phi)k})  =  \fix (\phi^{\mm (\phi)})$ for $k \in  \Z^{*}$
        by Remark \ref{rem:fi}, 
        we obtain the equality $ \fix (\phi^{\mm (\phi)})  = \cap_{k \in \Z} \fix (\phi^{k})$ of germs of analytic set at 
        ${\bf 0}$. This uniform period property motivates the next definition.
 \begin{defi} \cite[Definition 20]{JR:stability_closed_leaves}
    Let $G < \diff{}{n}$. We define the {\it torsion locus} $\fg{G}$ of $G$ as the germ
    $\fg{G} = \cap_{\phi \in G, \, \mm (\phi)=1} \fix (\phi) = \cap_{\phi \in G} \fix (\phi^{\mm (\phi)})$
    of analytic set at ${\bf 0}$. Analogously, we can define $\fg{G}$ for $G < \diffh{}{n}$ as a formal variety. 
\end{defi}
The next remark provides an alternative definition of the torsion locus for the finitely generated case. 
\begin{rem} \cite[Proposition 6]{JR:stability_closed_leaves}
    \label{rem:tor_loc_fg}
    We have  $\fg{G} = \fix (G_0)= \cap_{\phi \in G_0} \fix (\phi)$ if $G$ is finitely generated.  
\end{rem}
   The properties of the torsion locus are stronger for finitely generated subgroups $G$ of $\diff{}{n}$. 
   The next result stresses that $\fg{G}$ is the biggest germ $V$
   of analytic set at ${\bf 0}$ such that the  $G_{|V}$ is finite. 
\begin{lemma}
     \label{lem:fin_ind_g0}
     Let $G$ be a finitely generated subgroup of $\diff{}{n}$. Consider a finite index subgroup $H$ of $G$.
     Then $\fix (H) \subset \fg{G}$. Moreover, $\fg{G} = \fix (H)$ holds if $H < G_0$.
\end{lemma}
\begin{proof}
    The restriction $G_{|\fix (H)}$ is a finite group and hence $\fix (H) \subset \fg{G}$  \cite[Proposition 5]{JR:stability_closed_leaves}.      
    Moreover, if $H < G_0$ then $\fg{G} = \fix (G_0) \subset \fix (H)$ and hence $\fg{G} = \fix (H)$.
\end{proof}
 Let us remark that given a finitely generated $G < \diff{}{n}$, the torsion locus $\fg{G}$ is not the germ at ${\bf 0}$
    of the set of periodic points in general, but it contains the germs of periodic points of bounded, a priori, period. 
\begin{lemma}
    \label{lem:unif_bdd_orb}
    Let $G$ be a finitely generated subgroup of $\diff{}{n}$.
    Let $S$ be a set of points whose orbits are finite and their cardinals are uniformly bounded by above. 
    Then the germ $(S, {\bf 0})$ is contained in $\fg{G}$.
\end{lemma}
\begin{proof}
    The subgroup of $G$ whose elements $\phi$ satisfy $(S, {\bf 0}) \subset \fix (\phi)$ is a finite index normal subgroup of $G$
    by an argument of Epstein \cite[\S 7.2]{Epstein:leaves_compact}. 
    Now $(S, {\bf 0}) \subset \fg{G}$ is a consequence of Lemma \ref{lem:fin_ind_g0}.
\end{proof}
    Next, we see that there are finitely many germs of analytic set of the form $\fix (H)$ ($= \fix \langle H, G_0 \rangle$), where 
    $H$ is a finite index subgroup of $G$.
\begin{rem}
    \label{rem:cont_g0}
    Let $G$ be a finitely generated subgroup of $\diff{}{n}$. 
    Consider a subgroup $H$ of $G$ containing $G_0$. 
    It is finitely generated since it is a finite index subgroup of a finitely generated group. 
    By choosing a finite generator set $\mathcal{S}_H$ of $H$, we obtain representatives 
    of all elements of $H$ defined in a neighborhood of $U_H \cap \fix (H)$, where $U_H$ is
    an open neighborhood of ${\bf 0}$ in $\C^{n}$.
    Since $|G:G_0|< \infty$, there are finitely many subgroups $H$ of $G$ containing $G_0$ and thus
    we can choose $U=U_H$ that does not depend on $H$.
    So, given ${\bf z}_{0}  \in U   \cap \fg{G}$, the germ 
    $\phi_{{\bf z}_{0}}$ of $\phi$ at ${\bf z}_{0}$ is well-defined for all ${\bf z}_{0} \in U \cap \fg{G}$
    and $\phi \in G$ such that ${\bf z}_0 \in \fix (\phi)$.
\end{rem}
    We introduce the next definitions to study the dependence of the torsion locus with respect to the base point.
\begin{defi}
     Given ${\bf z}_{0} \in U \cap \fg{G}$, we define 
     $G [{\bf z}_{0}] = \{ \phi \in G :  {\bf z}_0 \in \fix(\phi) \}$
     and $G ({\bf z}_{0}) = \{ \phi_{{\bf z}_0} : \phi \in G[  {\bf z}_0 ] \}$.
     We define $G_0 ({\bf z}_{0})$ as the image
     of   $G_0$  by the map 
     $\phi \mapsto \phi_{{\bf z}_{0}}$. 
\end{defi}
\begin{rem}
    Note that $G [{\bf z}_{0}] $ is a finite index normal subgroup of $G$ containing 
    $G_0$ and such that ${\bf z}_{0} \in \fix (G [{\bf z}_{0}])$.
\end{rem}

\subsection{Continuity types of the torsion locus}
\label{subsec:cont_typ_tor}
    Let $G$ be a finitely generated subgroup of $\diff{}{n}$.  
    The map ${\bf z}_{0} \mapsto \fg{G ({\bf z}_{0})}$ is defined on $\fg{G}$.
    The ideal situation (continuity of the torsion locus) happens if there exists a representative 
    $W$ of $\fg{G}$ such that the equality  $(W, {\bf z}_1) = \fg{G ({\bf z}_{1})}$ 
    of germs holds for any 
    ${\bf z}_1 \in W$. This is not the case in general (Example \ref{exa:non_cont}). 
    Anyway, 
    we will see that the family ${( \fg{G ({\bf z}_{0})})}_{{\bf z}_0 \in \fg{G}}$ of germs of analytic sets 
    is lower semicontinuous in  Proposition \ref{pro:lower} of subsection \ref{subsec:semi_tor_dif}. 
    Let us remark that semicontinuity of the torsion locus 
    is the key ingredient of the proof of Theorem \ref{thm:global_torsion}.

    The continuity of the torsion locus is treated in subsection \ref{subsec:cont_tor_dif}, where we give a sufficient condition: 
    having constant eigenvalues along subvarieties of $\fg{G}$ (Definition \ref{def:cte_eig} and Proposition \ref{pro:cont_dif}).
    We will see that such condition is satisfied for closed leaves foliations (Proposition \ref{pro:closed}). 
    Theorems \ref{thm:global_torsion2} and \ref{thm:global_torsion_cl} are consequences of the continuity of the torsion locus. 

    Finally,  since $\fg{G} = \fix (G_0)$, it makes sense to study the continuity of 
    $G_0$ (and not just of $\fix (G_0)$) with respect to ${\bf z}_0 \in \fg{G}$.
    We will see that constant eigenvalues plus $G$ being
    virtually solvable imply continuity of $G_0$. Again, these conditions are satisfied by closed leaves foliations. 
    The continuity of $G_0$ makes much easier the study of non-irreducible analytic sets of compact leaves and is key in the proofs
    of Theorems \ref{thm:global_torsion3}, \ref{thm:global_torsion_cl2} and the main theorem (Theorem \ref{thm:main}).

\subsection{Semicontinuity of the torsion locus}
\label{subsec:semi_tor_dif}
In this subsection we show the lower semicontinuity of the torsion locus 
(Proposition \ref{pro:lower}) and moreover, that it is not continuous in general. 
\begin{pro}
    \label{pro:lower}
    Let $G$ be a finitely generated subgroup of $\diff{}{n}$. 
    Consider a representative $W$ of the germ $\fg{G ({\bf z}_{0})}$.
    Then $(W, {\bf z}_1)$ is a union of irreducible components of 
    $\fg{G ({\bf z}_{1})}$ for any ${\bf z}_1$ in a neighborhood of ${\bf z}_0$ in $W$.
\end{pro}
\begin{proof}
    We can suppose ${\bf z}_0 = {\bf 0}$ and that $W$ is
    a representative of the analytic set $\fg{G}$ with local conic structure 
    \cite[Lemma 3.2]{Burghelea-Verona:local_analytic} \cite[Theorem 2.10]{Milnor:hypersurfaces}
    without loss of generality. 
    Since $|G({\bf z}_1) : G_0 ({\bf z}_1)| \leq |G: G_0|$,
    the restriction of $G({\bf z}_1)$ to $(W, {\bf z}_1)$ is a finite group and hence
    $(W, {\bf z}_1) \subset  \fg{G ({\bf z}_{1})}$
    for any ${\bf z}_1$ near ${\bf 0}$ in $W$. 
    
     Fix ${\bf z}_1 \in W$ near ${\bf 0}$. Consider the homomorphism of groups
    \[ \begin{array}{ccc}
    G_0  & \to & \frac{ G({\bf z}_1)}{G({\bf z}_{1})_{0}} \\
    \phi & \mapsto & \phi_{{\bf z}_{1}} G({\bf z}_{1})_{0}
    \end{array}\]
    and its kernel $H$.  
    It is a finite index subgroup of $G_0$, and hence of $G$.
    Moreover, $H({\bf z}_1)$ is a finite index subgroup of $G({\bf z}_1)$ contained in $G({\bf z}_1)_{0}$.
    We get  $\fg{G ({\bf z}_{1})} = (\fix (H), {\bf z}_{1})$ 
     by Lemma \ref{lem:fin_ind_g0}. Moreover, we know that $(W, {\bf z}_1) = (\fix (G_0), {\bf z}_1)$ holds by
     Remark \ref{rem:tor_loc_fg}.

     Consider an irreducible component $V$ of $W$. 
     Now, let $V'$ be an irreducible component of $\fix (H)$ containing $V$ and 
     defined in a neighborhood of $V$. 
     Since $(\fix (G_0), {\bf 0}) = (\fix (H), {\bf 0})$ by Lemma \ref{lem:fin_ind_g0}, 
     we obtain $(\fix (G_0), {\bf z}_{1}')  =  (\fix (H), {\bf z}_{1}')$ for generic ${\bf z}_{1}' \in V$
     near ${\bf 0}$. This implies that $V$ and $V'$ have the same dimension and, moreover, they
     coincide since they are irreducible.
     Notice that $(V', {\bf z}_1)$ is a finite union of local irreducible 
     components of $(\fix (H),  {\bf z}_1)$.
     Thus, by varying $V$ in the set of irreducible components of $W$, 
     we obtain that $(W, {\bf z}_1)$ is a union of irreducible components of
     $\fg{G ({\bf z}_{1})}$.
\end{proof}
    The next example makes clear that whereas the torsion locus is  semicontinuous, it is not in general 
    continuous with respect to the base point. 
\begin{example}
    \label{exa:non_cont}
    Consider the vector field $X = (z_2 - z_1) z_2 \frac{\partial}{\partial z_2}$ and its 
    time-$1$ map $\phi \in \diff{}{2}$. We have $\fg{\langle \phi \rangle} = \{  (z_2 - z_1) z_2 =0 \}$.
    Let ${\bf z}_1 = (z_{1,0},0)$ near ${\bf 0}$ such that 
    $z_{1,0} \in 2 \pi i \Q^{*}$. The eigenvalues of the linear part of $X$ at ${\bf z}_1$
    are $0$ and $-z_{1,0}$. Since the linear part of $X_{|z_1 = z_{1,0}}$ has the  non-zero eigenvalue $-z_{1,0}$, 
    it is analytically linearizable and hence, given $m \in   \Z_{\geq 1}$ such that $m z_{1,0} \in 2 \pi i \Z$, we obtain
    \[ (\{z=z_{1,0}\}, {\bf z}_{1}) \subset (\fix (\phi_{{\bf z}_1}^{m}) , {\bf z}_{1}) \subset (\fg{\langle \phi_{{\bf z}_1} \rangle}, {\bf z}_{1}). \]
    It can be proved that $(\fg{\langle \phi_{{\bf z}_1} \rangle}, {\bf z}_{1}) = (\{ (z_1 - z_{1,0}) z_2 =0\}, {\bf z}_{1})$ but, anyway, 
    it is clear that $(\fg{\langle \phi \rangle}, {\bf z}_1) \neq (\fg{\langle \phi_{{\bf z}_1} \rangle}, {\bf z}_{1})$.
    So, the torsion locus is not continuous in general. 
\end{example}   
\subsection{Continuity of the torsion locus}  
\label{subsec:cont_tor_dif}
    In order to obtain continuity of the torsion locus, 
    we need to impose conditions on $G$. The next property is a  natural sufficient condition
    (Proposition \ref{pro:cont_constant})
    since it is satisfied by closed leaves foliations as a consequence of the Stable Manifold Theorem (Proposition \ref{pro:closed}).
\begin{defi} 
    \label{def:cte_eig}
    Let $G$ be a finitely generated subgroup of $\diff{}{n}$.
    Consider a union $V$ of irreducible components of $\fg{G}$. 
    We say that $\phi \in G$  has constant eigenvalues at $V$ if
    the map ${\bf z} \to \spec (D_{{\bf z}} \phi^{m})$ 
    is constant in a neighborhood of ${\bf 0}$ in $V \cap \fix (\phi^{m})$ for any $m \in \zz$.
    We say that $G$ has constant eigenvalues at $V$ if $\phi$ does for any $\phi \in G$.
\end{defi}
    Unsurprisingly, constant eigenvalues for $\phi$ can be checked out just for  $\phi^{\mm (\phi)}$.
\begin{lemma}
    \label{lem:cte_eig_it}
    Consider the setting in Definition \ref{def:cte_eig}.
    Then $\phi$ has constant eigenvalues at $V$
    if and only if  ${\bf z} \to \spec (D_{{\bf z}} \phi^{m})$  is constant in a neighborhood of ${\bf 0}$ in $V$
    for some $m \in \mm(\phi) \zz^{*}$. In particular, given $r \in \zz^{*}$, we have that $\phi$ has constant eigenvalues
    at $V$ if and only if $\phi^{r}$ does. 
\end{lemma}
\begin{proof}
    The sufficient condition is obvious since $\fix(\phi^{\mm (\phi)}) = \fix (\phi^{m})$
    (Remark \ref{rem:emb:ind}) and  $V \subset \fix(\phi^{\mm (\phi)})$.
    Suppose that ${\bf z} \to \spec (D_{{\bf z}} \phi^{m})$  is constant in  $V$.
    Since $\fix (\phi^{r}) \subset \fix(\phi^{\mm (\phi)})$ for 
    any $r \in \zz^{*}$ by Lemma  \ref{lem:fin_ind_g0} applied to 
    $G= \langle \phi \rangle$ and $H= \langle \phi^{r} \rangle$, 
    it follows that ${\bf z} \to \spec (D_{{\bf z}} \phi^{m})$
    is constant in $V \cap \fix (\phi^{r})$ and the analogous property holds for ${\bf z} \to \spec (D_{{\bf z}} \phi^{r})$. 
\end{proof}
    Next, we compare the embeddability index for germs associated to a diffeomorphism at different base points.
\begin{pro}
    \label{pro:cont_constant}
    Let $G$ be a finitely generated subgroup of $\diff{}{n}$. 
    Consider an irreducible component $V$ of $\fg{G}$. Suppose $G$ has constant eigenvalues at $V$. Then 
    $G({\bf z}_1)$ has constant eigenvalues at $V$ and 
    \begin{equation}
    \label{equ:11}
     \{ \phi_{{\bf z}_1} : \phi \in G, \, \mm (\phi)=1 \} =  \{ \psi \in G({\bf z}_{1}): \mm (\psi)=1 \} . 
    \end{equation}
    for any ${\bf z}_1$ in a neighborhood of ${\bf 0}$ in $V$.
    The same conclusion holds if there exists ${\bf z}_0 \in V$ sufficiently
    close to ${\bf 0}$ such that $G ({\bf z}_{0})$ has constant eigenvalues at $(V, {\bf z}_0)$.
\end{pro}
\begin{proof}
     Let ${\bf z}_0 \in V$ near ${\bf 0}$. 
    The group $G[{\bf z}_0]$ has constant eigenvalues at $V$ if and only if $G ({\bf z}_{0})$ has constant eigenvalues at $(V, {\bf z}_0)$.
    Moreover, since $|G:G[{\bf z}_0]| < \infty$, 
    $G$ has constant eigenvalues at $V$ if and only if $G[{\bf z}_0]$ does by Lemma \ref{lem:cte_eig_it}.
    So, $G$ has constant eigenvalues at $V$ if and only if $G ({\bf z}_{0})$ has constant eigenvalues at $(V, {\bf z}_0)$.
    
    Denote 
    \[ \mathcal{A}_{\bf 0} = \{ \phi \in G: \mm (\phi)=1 \} \ \ \mathrm{and} \ \  \mathcal{A}_{{\bf z}_{0}} = \{ \psi \in G({\bf z}_{0}): \mm (\psi)=1 \} . \]
    Note that $\mathcal{A}_{\bf 0}  \subset G_0 < G[{\bf z}_0]$.
    Suppose that $G$ has constant eigenvalues at $V$. Since $\mathcal{A}_{\bf 0}  \subset  G[{\bf z}_0]$, it follows that  
    $\{ \phi_{{\bf z}_0} : \phi \in  \mathcal{A}_{\bf 0} \} \subset G({\bf z}_{0})$.
    Since   $\mm (\phi_{\bf z})=1$ depends
    on $\spec  (D_{{\bf z}} \phi)$ and eigenvalues of $D_{{\bf z}} \phi$ are constant in $\fix (G[{\bf z}_0]) \cap V$, we deduce
    $\{ \phi_{{\bf z}_0} : \phi \in  \mathcal{A}_{\bf 0} \} \subset  \mathcal{A}_{{\bf z}_{0}}$. 
    Moreover, given $\psi \in \mathcal{A}_{{\bf z}_{0}}$, there exists $\phi \in G$ with $\phi_{{\bf z}_0} = \psi$;
    it satisfies that ${\bf z} \to \spec (D_{{\bf z}} \phi^{m})$, where $m = \mm (\phi)$,  is constant in  $V$
    by Lemma \ref{lem:cte_eig_it}. Therefore  ${\bf z} \to \spec (D_{{\bf z}} \phi)$ is constant in $\fix (G[{\bf z}_0]) \cap V$
    and this implies $ \spec (D_{{\bf 0}} \phi) =  \spec (D_{{\bf z}_0} \psi)$
    and then $\mm (\phi) = \mm (\psi) =1$.
    So, we get $\{ \phi_{{\bf z}_0} : \phi \in  \mathcal{A}_{\bf 0} \} =  \mathcal{A}_{{\bf z}_{0}}$. 
\end{proof}
    Now, we introduce the main result of this subsection.
\begin{pro}
    \label{pro:cont_dif}
    Let $G$ be a finitely generated subgroup of $\diff{}{n}$. 
    Consider a union $V$ of irreducible components of $\fg{G}$ such that $G$ has constant eigenvalues at $V$.
    Then the map ${\bf z}_0 \mapsto \fg{G ({\bf z}_{0})}$ 
    is continuous in a neighborhood of ${\bf 0}$ in $V$.  
\end{pro}
\begin{proof}
    In order to show continuity for ${\bf z}_0 \in V$, we can 
    suppose ${\bf z}_0 = {\bf 0}$ without loss of generality.  
    Consider the notations in Proposition \ref{pro:cont_constant}.
    
    Let ${\bf z}_0 \in V$ near ${\bf 0}$. 
    We have  $\{ \phi_{{\bf z}_0} : \phi \in  \mathcal{A}_{\bf 0} \} =  \mathcal{A}_{{\bf z}_{0}}$ by 
    Proposition \ref{pro:cont_constant}. We obtain 
    \[ \fg{G({\bf z}_{0})}  = \cap_{\psi \in \mathcal{A}_{{\bf z}_{0}} } \fix (\psi) = (\cap_{\phi \in \mathcal{A}_{\bf 0}} \fix(\phi), {\bf z}_0)=
    (\fg{G}, {\bf z}_0) \]
    and thus ${\bf z}_0 \mapsto \fg{G ({\bf z}_{0})}$ is continuous at ${\bf 0}$ in $V$.
\end{proof}
\subsection{Continuity of the connected component of $\id$}
\label{subsec:contg0}
Since the action of a finitely generated subgroup $G$ of $\diff{}{n}$ on $\fg{G}$ is a finite group, and indeed a quotient of $G/G_0$, it is useful to study the dependence
of $G_0$ with respect to the base point ${\bf z}_0$. 
More precisely, we want to determine the relation between $G ({\bf z}_{0})_{0}$ and $G_0 ({\bf z}_{0})$ for ${\bf z}_0 \in \fg{G}$
(Proposition \ref{pro:contg0}).
Here, we assume constant eigenvalues as in subsection \ref{subsec:cont_tor_dif} plus $G$ being virtually solvable. 

\subsubsection{Triangularizable matrix groups}
Notice that a connected solvable matrix group is triangularizable by Lie-Kolchin's theorem (cf. \cite[Section 17.6, p. 113]{Humphreys}), 
so our working hypothesis leads us to   triangularizable groups. Here, we present some of their 
elementary properties. We consider the Zariski topology for algebraic matrix groups.
\begin{defi}
    \label{def:d}
    Let us fix a base of $\C^{n}$. We denote by $B_{n}$ and $U_n$ the group of $n \times n$ complex regular upper triangular matrices
    and its subgroup of unipotent matrices respectively. We consider the 
    morphism of groups $\mathfrak{D}: B_{n} \to \gl$ defined by 
    \[ \mathfrak{D} \left( \begin{array}{cccc}
    a_{11} & a_{12} & \hdots & a_{1n} \\
    0 & a_{22} & \hdots & a_{2n} \\
    \vdots & \vdots & \ddots & \vdots \\
    0 & \hdots &  0 & a_{nn} 
    \end{array} \right) = \left( \begin{array}{cccc}
    a_{11} & 0 & \hdots & 0 \\
    0 & a_{22} & \hdots & 0 \\
    \vdots & \ddots & \ddots & \vdots \\
    0 & \hdots &  0 & a_{nn} 
    \end{array} \right) . \]
    Note that $\mathfrak{D} (B_{n})$ is the group of regular diagonal matrices.
\end{defi}
\begin{rem}
    \label{rem:uni_con}
    Let $A \in U_n$; there exists a unique nilpotent operator $M$ on $\C^{n}$ with $A = \exp (M)$.
    We have $\overline{\langle A \rangle} = \overline{\langle A \rangle}_{0} = \{ \exp (t M) : t \in \C \}$ (cf. \cite[section II.7.3]{Borel}).  
    Let $G$ be a subgroup of $U_n$, it satisfies $\overline{G} \subset \overline{U_n} = U_n$. Moreover, 
    we have
    \[ A \in \overline{\langle A \rangle} = \overline{\langle A \rangle}_{0} \subset \overline{G}_0 \]
    for any $A \in \overline{G}$. Therefore, we obtain $\overline{G} = \overline{G}_0$ and $G = G_0$.  
\end{rem}
\begin{lemma}
    \label{lem:diag}
    Let $G$ be a subgroup of $B_{n}$.      
    Then the Zariski-closure $\overline{G}$ of $G$ is connected if and only if $\overline{\mathfrak{D}(G)}$ is connected.
\end{lemma}
\begin{proof}
    Denote by $\mathcal{D}$ the group of diagonal matrices and $L = \mathfrak{D} (G)$. 
    Since $\mathfrak{D}$ is a morphism of algebraic groups, we obtain
    \[ \mathfrak{D} (\overline{G}) = \overline{\mathfrak{D} (G)} = \overline{L} \subset \overline{\mathcal{D}} = \mathcal{D}. \]
    Since $B_n$ is an algebraic matrix group, it follows that $\overline{G} < \overline{B}_n = B_n$.
    The kernel of the morphism $\mathfrak{D}: \overline{G} \to \mathcal{D}$ is the subgroup 
    $\overline{G} \cap U_n$. 
    It is a normal algebraic subgroup of $\overline{G}$. Thus, the map
    $\overline{\mathfrak{D}} : \overline{G}/(\overline{G} \cap U_n) \to \mathcal{D}$ induced by $\mathfrak{D}$
    is a morphism of algebraic groups.
    Therefore $\overline{\mathfrak{D}}:  \overline{G}/(\overline{G} \cap U_n) \to \overline{L}$ is an isomorphism of algebraic groups.
    
    Assume that $\overline{G}$ is connected. Since the  natural projection 
    $\pi: \overline{G} \to \overline{G}/ (\overline{G} \cap U_n)$ is a morphism of algebraic groups, 
    it follows that $\overline{G}/(\overline{G} \cap U_n)$ is connected 
    and hence its image $\overline{L}$ by $\overline{\mathfrak{D}}$ is connected too. 
    
    Suppose that $\overline{L}$ is connected. Since 
    $\overline{G} \cap U_n ={(\overline{G} \cap U_n)}_{0} \subset \overline{G}_0$ by Remark \ref{rem:uni_con},
    the images of the classes of $\overline{G}/\overline{G}_0$ by $\pi$ provide a partition of $\overline{G}/(\overline{G} \cap U_n)$ 
    in $|\overline{G}:\overline{G}_0|$ pairwise disjoint connected closed sets. Hence 
    the number of connected components of $\overline{G}/(\overline{G} \cap U_n)$  
    is equal to $|\overline{G}:\overline{G}_0|$. Since $\overline{G}/(\overline{G} \cap U_n)$ 
    is connected, because it is isomorphic to a connected algebraic group, 
    we deduce $\overline{G} = \overline{G}_0$, obtaining that $\overline{G}$ is connected.
\end{proof}
\subsubsection{Locally triangularizable families}
Assume that $G$ is a finitely generated subgroup of $\diff{}{}$. We have a natural map $\tau: G_0 \times \fg{G} \to \gl$ that associates
$D_{\bf z} \phi$ to $(\phi, {\bf z})$.  Let us remark that the continuity of $G_0$ on $\fg{G}$ depends heavily on the properties of $\tau$ that we study 
in this subsection.
\begin{defi}
    We denote by $\fl$ the complete flag variety in $\C^{n}$ whose elements are filtrations 
    \[ \{ {\bf 0} \} = V_0 \subset V_1 \subset V_2 \subset \hdots \subset V_n = \C^{n}, \]
    where $\dim (V_k) =k$ for any $0 \leq k \leq n$.
\end{defi}
\begin{defi}
    Consider a map $\tau: \Gamma \times S \to \mathrm{GL}(n,\C)$ such that $\Gamma$ is a  group, $S$ is a connected Riemann surface,
    \begin{itemize}
        \item $\tau (g, \cdot)$ is holomorphic for any $g \in \Gamma$;
        \item $\tau_s: \Gamma \to \mathrm{GL}(n,\C)$, defined by $\tau_{s}(g) = \tau (g,s)$, is a homomorphism of groups for any $s \in S$.
    \end{itemize}
    Denote $\Gamma_{s} = \tau_s (\Gamma)$. 
    We say that $\tau$ is a $S$-{\it family of representations} of $\Gamma$ in $\mathrm{GL}(n,\C)$.
    We say that $\tau$ is {\it locally triangularizable} if given any $s_0 \in S$ there exists a holomorphic map $\rho: \hat{U} \to \fl$
    and a finite ramified covering $\upsilon: \hat{U} \to U$, where $U$ is an open neighborhood $U$ fo $s_0$, 
    such that all the subspaces in the flag $\rho (s)$ are $\Gamma_{\upsilon(s)}$-invariant for any $s \in \hat{U}$.
\end{defi}
\begin{pro} 
    \label{pro:local_triang}
    Consider a $S$-family $\tau$ of representations of $\Gamma$ in $\mathrm{GL}(n,\C)$ such that $\Gamma$ is solvable and
    $\{ s \in S : \Gamma_{s} \ \mathrm{is \ triangularizable} \}$ is not a discrete closed set. 
    Then $\tau$ is locally triangularizable.
\end{pro}
\begin{proof}
    Consider the analytic set 
    \[ C = \{ (s, \mathsf{F}) \in S \times \fl : \mathsf{F} \ \mathrm{is} \ \Gamma_{s}-{\rm invariant} \} . \]
    Since $\fl$ is a complex projective manifold, the projection $\pi_1: C \to S$ is proper.
    So $\pi_1 (C)$ is either $S$ or a discrete closed subset of $S$. 
    Since the latter option is impossible by hypothesis, we deduce that $\Gamma_s$ is triangularizable for 
    any $s \in S$. 

    Given $s_0 \in S$, there exist $\mathsf{F}_0 \in \fl$ and an irreducible component $C'$ of $C$ 
    containing  $(s_0, \mathsf{F}_0)$ and not contained in $\pi^{-1} (s_0)$. We can find a holomorphic 
    curve $\gamma: D \to S \times \fl$, where $D$ is the unit disk in $\C$, 
    $\gamma (D) \subset C'$, $\gamma(0) = (s_0, \mathsf{F}_0)$  and $\pi_1 \circ \gamma$ is non-constant. 
    This can be achieved by considering the form of  $(C', (s_0, \mathsf{F}_0))$ provided by the local 
    parametrization theorem (cf. \cite{Demailly:complex_analytic}). Now, we define the map $\upsilon: D \to \upsilon (D)$ given by 
    $\upsilon =  \pi_1 \circ \gamma$. The construction implies that the map $\rho: D \to \fl$, given by 
    $\rho (z) = (\pi_2 \circ\gamma) (z)$ gives triangularizability near $s_0$, where
    $\pi_{2}: C \to  \fl$ is the natural projection.
\end{proof}
    Next, we  obtain rigidity results by combining the two working hypotheses in this subsection, namely constant eigenvalues and solvability.
\begin{pro} 
    \label{pro:ext_conn}
    Consider a $S$-family $\tau$ of representations of $\Gamma$ in $\mathrm{GL}(n,\C)$ such that $\Gamma$ is solvable
    and given any $g \in \Gamma$, the map $s \mapsto \spec (\tau (g,s))$ is constant in $S$. 
    Suppose that there exists $s_0 \in S$ such that $\Gamma_{s_0}$ is Zariski-connected. 
    Then $\Gamma_{s}$ is Zariski-connected for any $s \in S$.
\end{pro}
\begin{proof}
    Since $\Gamma_{s_0}$ is Zariski-connected and solvable, 
    it is triangularizable by Lie-Kolchin's theorem (cf. \cite[Section 17.6, p. 113]{Humphreys}).
    The triangularizable groups of matrices are exactly those whose derived group consists of unipotent elements
    (cf. \cite[Corollary 2.2.5]{Heydar-Rosenthal:simultaneous_triang}).
    Thus $\tau_{s_0} (\Gamma')$ consists of unipotent elements and so  $\Gamma_{s}' = \tau_{s} (\Gamma')$ does
    for any $s \in S$ by the hypothesis of constant nature of eigenvalues.
    Therefore $\tau$ is locally triangularizable by Proposition \ref{pro:local_triang}.
    
    Fix $s_0 \in S$. Up to a finite ramification and a holomorphic change of coordinates $F(s, {\bf z}) = (s, f(s,{\bf z}))$, linear
    in ${\bf z} \in \C^{n}$, we can suppose that $\Gamma_s$ is a subgroup of $B_n$ for any $s$ in a neighborhood 
    of $s_0$ in $S$. The hypothesis on eigenvalues implies that $\mathfrak{D}(\Gamma_s)$ (cf. Definition \ref{def:d}) is constant 
    in a neighborhood of $s_0 \in S$. Thus either all groups $\Gamma_s$ in a neighborhood of $s_0$ are connected or none
    of them is by Lemma \ref{lem:diag}.
    We obtain that the set $C$, consisting of $s \in S$ such that $\Gamma_s$ is Zariski-connected,
    is open and closed in the usual topology
    and then equal to $S$ since $S$ is connected.    
\end{proof}
\begin{lemma}
    \label{lem:vs}
    Let $G$ be a finitely generated virtually solvable subgroup of $\diff{}{n}$.
    Then $G({\bf z}_{0})$ is virtually solvable 
    for any ${\bf z}_0$ in a neighborhood of ${\bf 0}$ in $\fg{G}$. Moreover, if there exists 
    ${\bf z}_0$ sufficiently close to ${\bf z}_0$ such that $G({\bf z}_{0})$ is virtually solvable then 
    $G$ is virtually solvable.
\end{lemma}
\begin{proof}
    Let ${\bf z}_0 \in \fg{G}$ near ${\bf 0}$. Since $G[{\bf z}_0 ]$ is a subgroup of $G$, it is virtually solvable. Therefore   
    $G({\bf z}_0)$ is virtually solvable.
    
    Suppose $G({\bf z}_0)$ is virtually solvable. Then $G[{\bf z}_0 ]$ is virtually solvable and since $G[{\bf z}_0 ]$ is a finite index
    subgroup of $G$, it follows that $G$ is virtually solvable.
\end{proof}  
The next result provides the continuity of $G_0$ on $\fg{G}$, under the working hypotheses, 
since it shows that $G({\bf z}_{0})_{0}$ is the analytic continuation  $G_{0} ({\bf z}_0)$
of $G_0$. 
\begin{pro}
    \label{pro:contg0}
    Let $G$ be a finitely generated virtually solvable subgroup of $\diff{}{n}$. 
    Let $V$ be an  irreducible component of $\fg{G}$.
    Suppose that $G$ has constant eigenvalues at $V$.     
    Then we have 
    $G_{0} ({\bf z}_0) = G({\bf z}_{0})_{0}$ 
    for any ${\bf z}_0$ in a neighborhood of ${\bf 0}$ in $V$.
\end{pro}
\begin{proof}
    We can assume that $\dim (\fg{G}) \geq 1$ since otherwise the result is trivial.
    Since $G$ is virtually solvable, it follows that $G_0$, 
    its Zariski-connected component of $\id$, is solvable (Remark \ref{rem:der_length}). 
    We have a $V$-family $\tau: G_0 \times V \to \gl$ defined by $\tau (\phi, {\bf z}) = D_{\bf z} \phi_{\bf z}$.
    So by restricting $\tau$ to $G_0 \times S$, and varying $S$ in the set of complex curves contained in $V$, 
    we obtain that  $D_{{\bf z}_0}G_{0} ({\bf z}_0)$ is Zariski-connected for any ${\bf z}_0$
    near ${\bf 0}$ in $V$ by applying Proposition \ref{pro:ext_conn}.
    In particular, we obtain $\overline{G_{0} ({\bf z}_0)} = \overline{G_{0} ({\bf z}_0)}_0$ by Remark \ref{rem:zar_con}.
    Since $G_{0} ({\bf z}_0) \subset G({\bf z}_{0})$, it follows that 
    \[ G_{0} ({\bf z}_0)  = \overline{G_{0} ({\bf z}_0)} \cap G_{0} ({\bf z}_0) = \overline{G_{0} ({\bf z}_0)}_0 \cap G_{0} ({\bf z}_0) 
    \subset \overline{G ({\bf z}_0)}_0 \cap G ({\bf z}_0) = G({\bf z}_{0})_{0}
    \]
    for any ${\bf z}_0$ near ${\bf 0}$ in $V$.

    Let ${\bf z}_0 \in V$. Since $G_{0} ({\bf z}_0) \subset G({\bf z}_{0})_{0}$, 
    the group $H = \{ \phi \in G : \phi_{{\bf z}_0} \in G({\bf z}_{0})_{0} \}$ contains $G_0$.
    Let $\tau': H \times \fix (H) \to \gl$ be the $\fix (H)$-family 
    defined by $\tau' (\phi, {\bf z}) = D_{\bf z} \phi_{\bf z}$. 
    Let us remark that the group $G({\bf z}_0)$ is isomorphic to $G[{\bf z}_0]$ and hence virtually solvable. 
    Thus, $G({\bf z}_0)_0$ is solvable by Remark \ref{rem:der_length} and so is $H$ since $G({\bf z}_0)_0$
    and $H$ are isomorphic.

    Since $H({\bf z}_0)$ is Zariski-connected,  so is 
    $\tau' (H \times \{ {\bf z}_0 \})$ by Remark \ref{rem:zar_con}. 
    We restrict $\tau'$ to a curve 
    in $\fix (H) \cap V$ containing ${\bf 0}$ and ${\bf z}_0$ and apply Proposition \ref{pro:ext_conn}. 
    We obtain that $\tau' (H \times \{ {\bf 0} \})$ is Zariski-connected and so is $H$ by Remark \ref{rem:zar_con}.
    We get 
    \[ H = \overline{H} \cap H = \overline{H}_0 \cap H < \overline{G}_0 \cap G = G_0 \]
    and hence $H = G_0$ since we already proved $G_0 < H$.
    The previous discussion provides well-defined mutually inverse homomorphisms of groups  
    \[ \begin{array}{ccccc}
    G_0 & \to & G ({\bf z}_0)_{0}  \\
    \phi & \to & \phi_{{\bf z}_0}
    \end{array}  \ \ \mathrm{and} \ \ 
     \begin{array}{ccccc}
    G ({\bf z}_0)_{0} & \to & G_0  \\
    \phi_{{\bf z}_0} & \to & \phi
    \end{array} .  \]
    We get $G_{0} ({\bf z}_0) = G({\bf z}_{0})_{0}$ 
    for any ${\bf z}_0$ near ${\bf 0}$ in $V$. 
 \end{proof}


\section{Torsion loci of leaves}
\label{sec:tor_leaves}
The definition of torsion locus of a subgroup of $\diff{}{n}$ was introduced in \cite{JR:stability_closed_leaves}.
We provide the straighforward generalization for compact leaves of holomorphic foliations via the holonomy
representation (Definition \ref{def:torsion_locus}).
The torsion locus of a compact leaf $\la{}$ is a germ of analytic set in a neighborhood of $\la{}$.
Our goal is globalizing this object in order to profit from its properties to study foliations in K\"{a}hler manifolds, 
closed leaves foliations, compact foliations...
This is the main motivation for the study of the continuity of torsion loci of subgroups of $\diff{}{n}$ in 
section \ref{sec:cont_tor}. The first steps for the globalization of torsion loci for foliations are given in 
subsection \ref{subsec:ana_cont_tor} and developped further in section \ref{sec:cont_hol}.

First, we introduce some fundamental concepts in subsection \ref{subsec:hol} as   
the holonomy pseudogroup, finite orbits groups...  in subsection \ref{subsec:hol}.
We establish the analogue of torsion locus for compact leaves of foliations in subsection \ref{subsec:def_tor_loc}.
Subsection \ref{subsec:subanalytic} is related to some of our applications to compact foliations, 
where we need to extend the concept of torsion loci for foliations in manifolds with boundary.

\subsection{The holonomy group of a leaf}
\label{subsec:hol}
In order to provide a solid framework for our work, let us introduce pseudogroups of biholomorphisms and 
in particular the holonomy pseudogroup.
\begin{defi}
   Consider a family $\mathcal{G}$ of biholomorphisms $\phi: U_{\phi} \to V_{\phi}$, where $U_{\phi}$ and $V_{\phi}$ are open subsets of a complex
   manifold $T$. We say that $\mathcal{G}$ is a pseudogroup if 
   \begin{itemize}
      \item the identity map $\mathrm{id}_{U}: U \to U$ belongs to $\mathcal{G}$ for any open subset $U$ of $T$;
      \item it is closed for the composition, i.e. if $\phi, \psi \in \mathcal{G}$ and $V_{\phi} = U_{\psi}$, the map 
      $\psi \circ \phi: U_{\phi} \to V_{\psi}$ belongs to $\mathcal{G}$;
      \item it is closed for taking inverses, i.e. if $\phi \in \mathcal{G}$ then the map 
      $\phi^{-1}: V_{\phi} \to U_{\phi}$ belongs to $\mathcal{G}$;
      \item it is closed under restrictions, i.e. if $\phi \in \mathcal{G}$ and $U$ is an open subset of $T$ then 
      $\phi: U \cap U_{\phi} \to \phi (U \cap U_{\phi})$ belongs to $\mathcal{G}$;
      \item it is closed under pasting; i.e. if $\phi: U \to V$ is a biholomorphism such that there exists an open covering
      ${\{ U_j \}}_{j \in J}$ and a family $\{ \phi_j: U_j \to V_j \}$ in $\mathcal{G}$ such that 
      $\phi_{|U \cap U_j} \equiv (\phi_j)_{|U \cap U_j}$ for any $j \in J$, then $\phi \in \mathcal{G}$.
    \end{itemize}
\end{defi}
\begin{defi}
    \label{def:fu}
    Consider a holomorphic foliation $\F$ defined in a complex manifold $M$.
    Given ${\bf z} \in M$, we denote by $\la{{\bf z}}$ the leaf of $\F$ through ${\bf z}$.
    Given a subset $U$ of $M$, we denote
    by $\F_{U}$ the restriction of $\F$ to $U$.
\end{defi}
\begin{defi}
    Let $\mathcal{F}$ be a holomorphic foliation in a complex manifold $M$ and $T$ an analytic transverse section. 
    Consider an open subset $U$ of $M$.
    Given a biholomorphism $\phi: V \to V'$, where $V$ and $V'$ are open subsets of $T$, it belongs to the holonomy
    pseudogroup $\mathcal{H}_{\F, U, T}$ if given any ${\bf z}$ in $V$, there exists a path 
    $\gamma:[0,1] \to \la{{\bf z}} \cap U$ such that $\gamma (0) = {\bf z}$, $\gamma (1) = \phi ({\bf z})$
    and the germ $\phi_{{\bf z}}$ of $\phi$ at ${\bf z}$ is the holonomy map 
    $(T, {\bf z}) \to (T, \phi ({\bf z}))$ associated to $\gamma$.
\end{defi}
\begin{defi}
   Given a pseudogroup $\mathcal{G}$ in $T$ and ${\bf z} \in T$, we define $\mathcal{G}_{{\bf z}}$
   as the subgroup of $\mathrm{Diff} (T, {\bf z})$ of germs of elements of $\mathcal{G}$ that fix ${\bf z}$, i.e.
   $\mathcal{G}_{{\bf z}} = \{ \phi_{\bf z} : {\bf z}  \in \fix (\phi) \}$.
\end{defi}
Frequently, we consider local transverse sections that can be identified with a neighborhood of the origin in $\C^{n}$, where
$n$ is the codimension of the foliation and then $\mathrm{Diff} (T, {\bf z})$ is identified with $\diff{}{n}$.
\begin{defi}
    Given a leaf $\la{}$ and a transverse section $T$ such that ${\bf z} \in \la{} \cap T$, we define
    $\mathcal{H}_{\F, \la{}, T, {\bf z}}$ as  ${(\mathcal{H}_{\F, M, T})}_{{\bf z}}$.
    We denote $\mathcal{H}_{\F, \la{}, T, {\bf z}}$ by $\mathcal{H}_{\F, \la{}}$ if $T$ and ${\bf z}$ are implicit.
\end{defi}
\begin{rem}
    $\mathcal{H}_{\F, \la{}}$ is a subgroup of $\mathrm{Diff} (T, {\bf z})$ that is the image of the holonomy 
    representation $\pi_{1} (\la{}, {\bf z}) \to \mathrm{Diff} (T, {\bf z})$.
\end{rem}
\subsubsection{Closed leaves foliations and finite orbits holonomy subgroups}
We introduce here closed leaves foliations and how this property is equivalent to  the holonomy group having finite orbits. 
\begin{defi}
    \label{def:closed_leaves}
    Let $\F$ be a holomorphic foliation defined in a complex manifold $M$ and consider a compact leaf $\la{}$ of $\F$. 
    We say that $(\F, \la{})$ is a {\it closed leaves foliation} if there exists an open neighborhood $U$ of $\la{}$
    such that all leaves of $\F_{U}$ (cf. Definition \ref{def:fu}) are closed sets in $U$.
\end{defi}
\begin{defi}
    We say that a subgroup $G$ in $\mathrm{Diff} (T, {\bf z})$ has {\it finite orbits} if there exists a pseudogroup 
    $\mathcal{G}$ in $T$ whose orbits are finite sets and such that $G \subset \mathcal{G}_{{\bf z}}$.
\end{defi}
\begin{pro} \cite[Proposition 10]{JR:stability_closed_leaves}
    \label{pro:closed_iff_finite}
    Let $\F$ be a holomorphic foliation defined in a neighborhood of a compact leaf $\la{}$.
    Then $(\F, \la{})$ is a closed leaves foliation if and only if $\mathcal{H}_{\F, \la{}}$ has finite orbits.
\end{pro}
Finally, we define compact foliations.
\begin{defi}
    \label{def:compact}
    We say that a foliation in a connected compact manifold $M$ is {\it compact} if every leaf is compact. 
\end{defi}
\begin{rem}
     \label{rem:com_clo}
     Let $\F$ be a holomorphic compact foliation. Then 
     $(\F, \la{})$ is a closed leaves foliation for any leaf $\la{}$ of   $\F$.
\end{rem}

\subsection{Definition of torsion loci}
\label{subsec:def_tor_loc} 
We can generalize the notion of torsion locus for compact leaves of foliations
\begin{defi}
    \label{def:stable}
    Let $V$ a $\F$-invariant set. We say that a leaf $\la{}$ of $\F_{V}$ is {\it stable} if 
    there exists a neighborhood system of $\la{}$ in $V$ consisting of $\mathcal{F}$-invariant sets.  
    We say that $\F_{V}$ is {\it stable} if all its leaves are stable.
\end{defi}
\begin{defi}
    \label{def:torsion_locus}
    Let $\mathcal{L}$ be a compact leaf of a holomorphic foliation $\mathcal{F}$.
    Consider a transverse section $(T, {\bf z}_0)$ at ${\bf z}_0 \in \mathcal{L}$. 
    We define the torsion locus $\fg{\mathcal{L}}$ (with respect to $\mathcal{F}$)
    as the germ (at $\mathcal{L}$) of analytic subvariety obtained by saturating
    the torsion locus of the holonomy
    group $\mathcal{H}_{\mathcal{F},\mathcal{L}, T, {\bf z}_0}$.
\end{defi} 
\begin{rem}
    \label{rem:torsion_is_stable}
    It can be proved that 
    $\fg{\mathcal L}$ 
    does not depend on the
    choice of $T$ by typical holonomy arguments.
    Since $(\mathcal{H}_{\mathcal{F},\mathcal{L}})_{| \fg{\mathcal{H}_{\mathcal{F},\mathcal{L}}}}$
    is a finite group, it follows that $\fg{\mathcal L}$ consists of compact leaves of uniformly bounded volume by the Reeb local stability theorem 
    (cf. \cite[Theorem 3, Chapter IV]{Camacho-Lins_Neto:foliations}).
    In particular, $\F_{\fg{\mathcal L}}$ is stable.
\end{rem}
\begin{rem}
     It can happen that $\fg{\mathcal L} = (\mathcal{L}, \mathcal{L})$. In contrast, there are interesting cases 
     where $\dim (\fg{\la{}}) > \dim (\la{})$, for instance for closed leaves foliations (Proposition \ref{pro:closed}).
\end{rem}   
\begin{rem} \label{rem:tor_is_max} \cite[Proposition 9]{JR:stability_closed_leaves}
    By stability, there exists a neighborhood base ${(U_n)}_{n \in \nn}$ at $\mathcal{L}$ of representatives of  $\fg{\mathcal L}$
    such that $U_n$ is $\mathcal{F}$-invariant and consists of compact leaves for any $n \in \nn$.
    Moreover, $\fg{\mathcal L}$ is maximal with such a property. Indeed, if
    $W$ is a $\mathcal{F}$-invariant manifold containing $\mathcal{L}$ and such that 
    $\mathcal{L}$ has a $\mathcal{F}$-invariant neighborhood base in $W$ whose sets consist of compact leaves, 
    we obtain 
    $(W \cap T, {\bf z}_0) \subset (\fg{\mathcal{H}_{\mathcal{F},\mathcal{L}}}, {\bf z}_0)$  
    and hence $(W, \mathcal{L}) \subset \fg{\mathcal{L}}$.
\end{rem} 
    Next, we see that, essentially, there are countably many torsion loci. 
\begin{rem}
    \label{rem:countable} 
    The holonomy pseudogroup is countable since every element amounts to consider a finite sequence of flow boxes. 
    Since there are countably many choices of finite subsets of the holonomy pseudogroup, 
    we get countably many local analytic sets of fixed points of finitely generated subgroups of holonomy groups of leaves.
    Given a compact leaf $\la{0}$ and a transverse section $T$  at ${\bf z}_0 \in \la{0}$, 
    the group ${(\mathcal{H}_{\mathcal{F},\la{0}})}_0 \subset \mathrm{Diff} (T, {\bf z}_0) $ is finitely generated
    since it is a finite index subgroup of a finitely generated group. Therefore, the previous discussion implies that there 
    exists a countable family ${(W_{\la{}})}_{\la{} \in \mathcal{N}}$ (where $W_{\la{}}$ is a 
    representative of $\fg{\la{}}$) such that given any compact leaf $\la{0}$
    there exists a compact leaf $\la{1} \in \mathcal{N}$ such that $\fg{\la{0}} \subset (W_{\la{1}}, \la{0})$. 
\end{rem}
\subsection{Subanalytic nature of torsion loci}
\label{subsec:subanalytic}
Even if the ambient manifold $M$ is compact, sometimes it is useful to restrict 
ourselves to an open subset $U$ of $M$. 
We will work in $\overline{U}$ in order to keep the compact setting. In order to avoid artificial artifacts, we assume that the 
boundary $\partial U$ is real analytic. The torsion locus can be also defined in 
$\overline{U}$
and has good properties.
\begin{defi}
    \label{def:tul}
    Consider an open subset $U$. We denote  $\fg{\overline{U}, \la{}} = \{ {\bf z} \in \fg{\la{}} : \la{\bf z} \subset \overline{U} \}$.
\end{defi}
\begin{pro}
    \label{pro:subanalytic}
    Consider an open domain $U$ such that $\partial U$ is real analytic. 
    Suppose that $\la{}$ is a compact leaf contained in $\overline{U}$. 
    Then $\fg{\overline{U}, \la{}}$ is a germ of closed subanalytic set. 
\end{pro}
\begin{proof}
   If $\la{} \subset U$ there is nothing to prove since $\fg{\overline{U}, \la{}} = \fg{\la{}}$ is a germ of closed analytic set. 
   
   The space of leaves of $\fg{\la{}}$ is a germ of analytic set since it is the quotient 
   of $\fg{\mathcal{H}_{\mathcal{F},\mathcal{L}}}$
   by a finite group, namely the restriction of  $\mathcal{H}_{\mathcal{F},\mathcal{L}}$ to $\fg{\mathcal{H}_{\mathcal{F},\mathcal{L}}}$.
   So, by considering a small $\mathcal{F}$-invariant representative $W$  of $\fg{\la{}}$, we obtain that  
   the natural projection $\pi: W \to W / \mathcal{F}$ is analytic. 
   We can assume that $\overline{W}$ is semianalytic. Note that $\fg{\overline{U}, \la{}}$ is the germ at $\la{}$ of 
   the closed set $S:=\overline{W} \setminus \pi^{-1}(\pi (\overline{W} \setminus \overline{U}))$.
   Since $\overline{W} \setminus \overline{U}$ is semianalytic and $\pi$ is proper, it follows that $\pi (\overline{W} \setminus \overline{U})$
   is subanalytic. Therefore, $S$ is a (closed) subanalytic set by the theorem of the complement
   (cf.  \cite[Theorem 3.10]{bierstonemilman1988}). 
\end{proof} 
\subsection{Analytic continuation of torsion loci}
\label{subsec:ana_cont_tor}
Torsion loci are local objects. But a natural question is when they are the germs of global objects that can be 
obtained through analytic continuation.  
In order to address this issue, we define the analytic continuation of compact leaves. 
\begin{defi}
   \label{def:pl}
   Let $U \subset M$.
   We say that a path $\gamma:[0,1] \to M/\mathcal{F}$ is a 
   path of compact leaves in $U$
   if there exists a  piecewise real analytic path $\gamma' :[0,1] \to M$ such that 
   \begin{itemize}
   \item $\gamma (t) = \la{\gamma'(t)}$ is a compact leaf for any $t \in [0,1]$ and
   \item  $\gamma ([0,1],t) \subset \fg{\gamma (t)}$ for any $t \in [0,1]$.
   \end{itemize}
   Consider the set of leaves $\pa{U, \la{}}$ connected to $\la{}$ by a path of compact leaves in $U$. 
   We denote $\pa{\la{}} = \pa{M, \la{}}$.
   We say that a set of the form $\pa{U, \la{}}$ is a {\it path-torsion locus}.
\end{defi}
   We fix a Riemannian metric in $M$. It will be given by a K\"{a}hler form if $M$ is a K\"{a}hler manifold.
\begin{rem}
    \label{rem:path_tl}
    Path-torsion loci contain the torsion loci of their leaves. More precisely, 
    by construction and Proposition \ref{pro:lower},  given a compact leaf $\la{}$, we have 
    $(\fg{\la{}'}, \la{}') \subset (\pa{\la{}},  \la{}')$ for any 
    compact leaf $\la{}'$ contained in $\pa{\la{}}$. 
\end{rem}
A priori, path-torsion loci can have a wild behavior. But they have a tame behavior under next property. 
\begin{defi}
     \label{def:v-boundness}
     Let $S$ be an invariant set. We say that $S$ is v-{\it bounded} 
     if the leaf volume function is bounded in $S$. 
\end{defi}
\begin{rem}
      $\F_{S}$ is stable if $S$ is v-{\it bounded}.
 \end{rem}
\begin{rem}
     Definition \ref{def:pl} implies that, given a path  $\gamma:[0,1] \to M/\mathcal{F}$
     of compact leaves, $\gamma [0,1]$ is v-bounded.
     So $\F_{\gamma[0,1]}$ is stable.
\end{rem}   
\begin{defi}
     We denote by $\mathcal{K}_{\F}$ and $\mathcal{K}_{\F, b}$ the set of non-empty invariant continua and its subset of v-bounded invariant
     continua respectively.
 \end{defi}
  The next result is key to show that v-bounded path-torsion loci are compact analytic sets. 
\begin{lemma}
    \label{lem:unif_vol}
    Consider sequences ${({\bf z}_m)}_{m \in \nn}$, ${(\la{m})}_{m \in \nn}$ ${(V_m)}_{m \in \nn}$, where 
    $\la{m}$ is a compact leaf, ${\bf z}_m \in \la{m}$ and $(V_m, \la{m})$ is an irreducible component of $\fg{\la{m}}$
    for any $m \in \nn$. Suppose that ${\bf z}_0 = \lim_{m \to \infty} {\bf z}_m$ exists and 
    $\cup_{m=1}^{\infty} V_m$ is v-bounded.    
    Then $(V_m, \la{m})$ is contained in an irreducible component of $\fg{\la{{\bf z}_0}}$ of the same dimension for $m >>1$.
\end{lemma}
   To be precise, the lemma states that for any representative $W$ of $\fg{\la{{\bf z}_0}}$, we have
    $(V_m, \la{m})$ is an irreducible component of $(W, \la{m})$ for $m>>1$.
\begin{proof}
    Denote $\la{0} = \la{{\bf z}_0}$ and $S =\cup_{m=1}^{\infty} V_m$.
    The leaf $\mathcal{L}_0$ is equal to $\lim_{m \to \infty} \mathcal{L}_m$ and 
    compact by Bishop's theorem.
    Consider a transverse section $T$ at ${\bf z}_0$.   
    Since $S$ is v-bounded, 
    the cardinal of the orbits by $\mathcal{H}_{\mathcal{F},\mathcal{L}_0}$ of the points 
    in $T \cap S$ is also bounded by above. We deduce that 
    $(S \cap T, {\bf z}_0) \subset (\fg{\la{0}} \cap T, {\bf z}_0)$ by Lemma \ref{lem:unif_bdd_orb}.
    Consequently $(V_m, \la{m})$ is contained in an irreducible component of $\fg{\la{0}}$ of the same dimension 
    by Proposition \ref{pro:lower} for $m>>1$.
\end{proof}
The next definitions are intended to globalize the torsion loci of compact leaves and, also, to identify their 
irreducible components.
\begin{defi}
    \label{def:jf}
    Given a compact leaf $\mathcal{L}_0$ consider a transverse section $T$ at a point ${\bf z}_{0} \in \mathcal{L}_0$. 
    Consider a representative $Z_{ \mathcal{L}_0}$ of the germ of $\fg{\mathcal{H}_{\mathcal{F},\mathcal{L}_0}}$ in $(T, {\bf z}_{0})$
    that has local conic structure. We define $W_{\mathcal{L}_0}$ as the $\mathcal{F}$-saturated of $Z_{ \mathcal{L}_0}$.
    We denote by $\mathcal{J}_{\F}$ the set of irreducible components of the sets of the form $W_{\mathcal{L}_0}$, where 
    $\mathcal{L}_0$ varies in the set of compact leaves of $\mathcal{F}$. 
\end{defi}
\begin{defi}
    \label{def:irr_tor_locus}
    We say that $V_1, V_2 \in \mathcal{J}_{\F}$ are related if there exists a point ${\bf z}_0 \in V_1 \cap V_2$
    that is contained in the set of regular points of both $V_1$ and $V_2$ and such that $V_1$ and $V_2$
    coincide in the neighborhood of ${\bf z}_0$. Consider the smallest equivalence relation in $\mathcal{J}_{\F}$
    generated by the previous relation. Let $\mathcal{C}$ be an equivalence class, all its elements
    are analytic sets of the same pure dimension. 
    Let $W$ be the union of the sets in $\mathcal{C}$. 
    We say that $W$ is an  {\it irreducible global torsion locus} of $\mathcal{F}$. 
\end{defi}    
\begin{defi}
    \label{def:tor_locus}
    Denote by $\mathcal{I}_{\F}$ the set of irreducible global torsion loci of $\mathcal{F}$.
    We define the {\it global torsion locus} $\tl{\mathcal L}$ of $\mathcal{L}$
    as the union of the irreducible global torsion loci containing $\la{}$.
\end{defi}
\begin{rem}
    By construction an irreducible global torsion locus (resp. $\tl{\la{}}$, $\pa{\la{}}$) is $\mathcal{F}$-invariant and consists of compact leaves. 
    Morever, given a compact leaf $\la{}$ contained in  $W \in \mathcal{I}_{\F}$, we have
    $W \subset \pa{\la{}}$.  In particular $\tl{\la{}}$ is contained in $\pa{\la{}}$. 
\end{rem}
\begin{rem}
    \label{rem:countable_loc}
    The set $\mathcal{I}_{\mathcal{F}}$  of irreducible global torsion loci is countable by Remark \ref{rem:countable}.
\end{rem}
As it was hinted when introducing Definition \ref{def:v-boundness}, v-boundness guarantees much better properties for global torsion loci.
\begin{pro}
    \label{pro:bounded_analytic}
    Suppose that an irreducible global torsion locus $W$ is relatively compact, v-bounded and $\overline{W} \cap \mathrm{Sing} (\F) = \emptyset$. 
    Then $W$ is a compact analytic set. Moreover, $(W, \la{})$ is a union of irreducible components of $\fg{\la{}}$ for any leaf $\la{} \subset W$.
\end{pro}
\begin{proof}
    Let ${\bf z}_0 \in \overline{W}$.
    Consider a sequence ${({\bf z}_m)}_{m \in \nn}$ in $W$ converging to ${\bf z}_0$. 
    Denote by $\mathcal{L}_m$ the leaf containing ${\bf z}_m$ and by $V_{1}^{m}, \hdots, V_{j_m}^{m}$
    representatives of the irreducible components of $\fg{\la{m}}$ contained in $(W, \la{m})$ for $m \geq 0$.
    Let $W'$ be a representative of $\fg{\la{0}}$. 
    The leaf $\mathcal{L}_0$ is equal to $\lim_{m \to \infty} \mathcal{L}_m$ and 
    compact by Bishop's theorem. 
    Moreover,  given $1 \leq k \leq j_m$,  the germ $(V_{k}^{m}, \mathcal{L}_m)$
    is an irreducible component of $(W', \mathcal{L}_m)$
    for any $m>>1$  by Lemma  \ref{lem:unif_vol}.
    In particular, we obtain  $j_0 \geq 1$.
    So ${\bf z}_{0}$ belongs to $W$ and hence $W$ is closed.
    By construction $\cup_{k=1}^{j_0} V_{k}^{0}$ is a neighborhood of $\mathcal{L}_0$ in $W$ and, as a consequence,   
    $(W, \mathcal{L}_0)$ is a union of irreducible components of $\fg{\mathcal{L}_0}$. 
    Since $W$ is closed and analytic in a neighborhood of  
    any of its points, it is a closed analytic set. 
\end{proof}
   The next results are straightforward corollaries of Proposition \ref{pro:bounded_analytic}. 
\begin{cor}
    \label{cor:bounded_analytic_tp}
    Let $\la{}$ be a compact leaf of $\F$. Suppose that $\tl{\la{}}$ (resp. $\pa{\la{}}$) is 
    relatively compact, v-bounded and $\overline{\tl{\la{}}} \cap \mathrm{Sing} (\F) = \emptyset$ 
    (resp.  $\overline{\pa{\la{}}} \cap \mathrm{Sing} (\F) = \emptyset$). 
    Then $\tl{\la{}}$ (resp. $\pa{\la{}}$) is a compact analytic set.
    Moreover, $(\tl{\la{}}, \la{}') \subset \fg{\la{}'}$ (resp. $(\pa{\la{}}, \la{}')= \fg{\la{}'}$)
    for any leaf $\la{}' \subset\tl{\la{}}$ (resp. $\la{}' \subset\pa{\la{}}$).
\end{cor}
\begin{proof}
   The proof is the same as the proof of Proposition \ref{pro:bounded_analytic}
   replacing $W$ with $\tl{\la{}}$ (resp. $\pa{\la{}}$) and noting that ${\bf z}_0$ belongs to 
   $\tl{\la{}}$ (resp. $\pa{\la{}}$).
\end{proof}
\begin{cor}
    \label{cor:bounded_analytic_pul}
    Consider an open domain $U$ such that $\partial U$ is real analytic.
    Suppose that $\la{}$ is a compact leaf contained in $\overline{U}$.
    Assume that  $\pa{\overline{U}, \la{}}$ is relatively compact, v-bounded and 
    $\overline{\pa{\overline{U}, \la{}}} \cap   \mathrm{Sing} (\F) = \emptyset$. 
    Then $\pa{\overline{U}, \la{}}$ is a compact subanalytic set. Moreover, 
     $(\pa{\overline{U}, \la{}}, \la{}')$ is equal to 
    $\fg{\overline{U}, \la{}'}$
    for any leaf $\la{}' \subset \pa{\overline{U}, \la{}}$.
\end{cor} 
\begin{proof}
    Again the proof is almost the same as in  Proposition \ref{pro:bounded_analytic}, replacing $W$ with $\pa{\overline{U}, \la{}}$
    and noting that $(\pa{\overline{U}, \la{0}}, \la{0})$ is a germ of closed subanalytic set (Proposition \ref{pro:subanalytic})
    and hence $\la{0}$ has a neighborhood system of representatives of $(\pa{\overline{U}, \la{0}}, \la{0})$
    that are path connected and triangularizable  \cite[Theorem 0.2]{bierstonemilman1988}.  
    We obtain  $\pa{\overline{U}, \la{}} =  \pa{\overline{U}, \la{0}}$ and thus $\pa{\overline{U}, \la{}}$ is a compact subanalytic set.
\end{proof} 
\section{Continuity properties of the holonomy group of a leaf}
\label{sec:cont_hol}
We already studied the continuity of the torsion loci (and the connected component of identity) of a finitely generated group 
$G < \diff{}{n}$ along $\fg{G}$ (Propositions   \ref{pro:lower}, \ref{pro:cont_dif} and \ref{pro:contg0}).
These properties generalize for torsion loci of leaves. Anyway, the most interesting results in this subsection
are associated to the analogues of the hypotheses in subsection \ref{subsec:contg0} (constant eigenvalues and virtual solvability)
for the case of torsion loci of leaves, where
we can control the variation of geometric properties (homological, intersections with transverse sections, volume of leaves...).

First, we generalize the constant eigenvalues hypothesis for torsion loci.
\begin{defi}
    Let $T$ be a transverse section at ${\bf z}_0 \in \mathcal{L}$, where $\mathcal{L}$ is a compact leaf.
    Consider an irreducible component $V_T$ of $\fg{\mathcal{H}_{\mathcal{F},\mathcal{L}}}$. 
    We say that the irreducible component $V$ of $\fg{\mathcal L}$ containing $V_T$ has constant eigenvalues if
    $\mathcal{H}_{\mathcal{F},\mathcal{L}}$ has constant eigenvalues at $V_T$.
\end{defi}
\begin{rem}
    The property depends on the germ at $\mathcal{L}$ of $V$ 
    by usual holonomy arguments.
\end{rem}
\begin{defi}
     We denote by $\fg{\mathcal L}^{c}$ the union of the irreducible components of   $\fg{\mathcal L}$
    that have constant eigenvalues.
\end{defi}
\begin{pro}
    \label{pro:global_torsion2}
    Consider representatives  $W^{c}$ and $W$ of $\fg{\la{}}^{c}$ and  $\fg{\la{}}$ respectively 
    defined in a small neighborhood of $\la{}$ such that $W^{c}$ is a closed subset of $W$.
    Then $\fg{\la{}'} \subset (W, \la{}')$ for any compact leaf $\la{}'$ contained in $W^{c}$.
\end{pro}
\begin{proof} 
    The result derives from
    the  continuity of $\fg{\mathcal L}$ along $W^{c}$ (Proposition \ref{pro:cont_dif}). 
\end{proof}
\begin{defi}
    Consider an irreducible global torsion locus $W$ of $\mathcal{F}$.  
    We say that $W$ has constant eigenvalues if there exists  a leaf $\mathcal{L}_0 \subset W$ such that 
    the irreducible components of $(W, \mathcal{L}_0)$ have constant eigenvalues.
\end{defi}
\begin{defi}
    Consider a path $\gamma:[0,1] \to M/\mathcal{F}$ of compact leaves.
    We say that $\gamma$ has constant eigenvalues if
     $\gamma ([0,1],t) \subset \fg{\gamma (t)}^{c}$ for any $t \in [0,1]$.
     Consider the set of leaves $\pa{U, \la{}}^{c}$ connected to $\la{}$ by a path of compact leaves in $U$ with constant eigenvalues. 
     We denote $\pa{\la{}}^{c} = \pa{M, \la{}}^{c}$.
\end{defi} 
Next remark connects the above definitions of constant eigenvalues.
\begin{rem}
    \label{rem:prop_cte}
    Consider an irreducible global torsion locus $W$ of $\mathcal{F}$ and a compact leaf  $\la{0}$ 
    such that  $(W, \la{0})$ has constant eigenvalues. 
    By definition, there exists $V_0 \in \mathcal{J}_{\F}$ such that $\la{0} \subset V_0 \subset W$ and 
    $(V_0, \mathcal{L}_0) \subset \fg{\la{0}}^{c}$. 
    Thus $(V_0, \mathcal{L}) \subset \fg{\la{}}^{c}$ 
    for any leaf $\la{} \subset V_0$ by Proposition \ref{pro:cont_constant}.
    Suppose now that    $V_1 \in \mathcal{J}_{\F}$ and there exists a point ${\bf z}_0 \in V_0 \cap V_1$
    that is contained in the set of regular points of both $V_0$ and $V_1$ and such that $(V_0, \la{{\bf z}_{0}}) = (V_1, \la{{\bf z}_{0}})$.
    Since $(V_1, \la{{\bf z}_{0}})  \subset \fg{\la{{\bf z}_0}}^{c}$, 
    it follows that  $(V_1, \la{})  \subset \fg{\la{}}^{c}$ 
    for any leaf $\la{} \subset V_1$  by Proposition \ref{pro:cont_constant}. By iterating this argument, we obtain 
    $(V', \la{}') \subset   \fg{\la{}'}^{c}$ 
    for any $V' \in \mathcal{J}_{\F}$ in the same equivalence class as 
    $V$ and any leaf $\la{}' \subset V'$. In particular  $(W, \la{}) \subset \fg{\la{}}^{c}$, i.e. 
    $(W, \la{})$ has constant eigenvalues, for any leaf $\la{} \subset W$. We obtain $W \subset \pa{\la{0}}^{c}$.
\end{rem}
Next, we see that the variation of the geometric properties of $\la{{\bf z}}$ depends on the variation of 
$|\mathcal{H}_{\mathcal{F},\la{{\bf z}}} :{(\mathcal{H}_{\mathcal{F},\la{{\bf z}}})}_0|$ for ${\bf z} \in \fg{\la{}}^{c}$
if $\mathcal{H}_{\mathcal{F},\la{}}$ is virtually solvable. This is very useful since it allows to show, 
for instance, that $\pa{\la{}}$ is v-bounded under natural conditions (Theorem \ref{thm:global_torsion3}) and hence
a compact analytic set.
 \begin{pro}
    \label{pro:cont_vol}
    Let $\la{}$ be a compact leaf such that $\fg{\la{}}^{c} \neq \emptyset$ 
    and $\mathcal{H}_{\mathcal{F},\la{}}$ is virtually solvable. 
    Consider a transverse section $T$ (non-necessarily holomorphic)  that is smooth and properly embedded 
    in a neighborhood of $\la{}$. Then, the function 
    \begin{equation}
    \label{equ:cont_tr}
     {\bf z} \mapsto   |\mathcal{H}_{\mathcal{F},\la{{\bf z}}} :{(\mathcal{H}_{\mathcal{F},\la{{\bf z}}})}_0| \sharp (\la{\bf z} \cap T)
     \end{equation}
    is constant in a neighborhood of $\la{}$ in $\fg{\la{}}^{c}$. 
    In particular,  the function
    \begin{equation}
    \label{equ:cont_vol}
     {\bf z} \mapsto \mathrm{vol} (\la{{\bf z}}) |\mathcal{H}_{\mathcal{F},\la{{\bf z}}} :{(\mathcal{H}_{\mathcal{F},\la{{\bf z}}})}_0| 
     \end{equation}
    is continuous in $\fg{\la{}}^{c}$ at $\la{}$. Moreover, 
    \begin{equation}
    \label{equ:cont_vol_i}
     {\bf z} \mapsto  
     |\mathcal{H}_{\mathcal{F},\la{{\bf z}}} :{(\mathcal{H}_{\mathcal{F},\la{{\bf z}}})}_0|   \int_{\la{{\bf z}}} \omega   
     \end{equation}
     is constant in a neighborhood of $\la{}$ in $\fg{\la{}}^{c}$ if $\omega$ is a closed $2 \dim (\mathcal{F})$-form
     defined in a neighborhood of $\la{}$.
     In particular the function \eqref{equ:cont_vol} is constant in a neighborhood of $\la{}$ in $\fg{\la{}}^{c}$
     if $M$ is a K\"{a}hler manifold.
\end{pro}
\begin{proof}
    Consider a  holomorphic  transverse section $T'$ at ${\bf z}_0 \in \la{}$.  
    We can assume that $T'$ (resp. $\overline{T'}$) is homeomorphic to an open (resp. closed) $2 \dim (\F)$-dimensional ball and 
    $\la{} \cap \overline{T'} = \la{} \cap T' = \{ {\bf z}_0 \}$.  Note that 
    \[(T' \cap \fg{\la{}}, {\bf z}) = \fix ({(\mathcal{H}_{\mathcal{F},\mathcal{L}_{\bf z}})}_0) \]
    for any ${\bf z}$ in a neighborhood of ${\bf z}_0$ in $T' \cap \fg{\la{}}^{c}$ by Propositions \ref{pro:cont_dif} and \ref{pro:global_torsion2}.
    Moreover, Proposition \ref{pro:contg0}
    implies the continuity of ${(\mathcal{H}_{\mathcal{F},\mathcal{L}'})}_0$ in a neighborhood of $\mathcal{L}$
    in $\fg{\la{}}^{c}$. Since $\mathcal{H}_{\mathcal{F},\la{}} ({\bf z}) = \mathcal{H}_{\mathcal{F},\la{{\bf z}}} $
    (and hence  ${(\mathcal{H}_{\mathcal{F},\la{}})}_0 ({\bf z}) = {(\mathcal{H}_{\mathcal{F},\la{{\bf z}}})}_0$ by 
    Proposition \ref{pro:contg0}), it follows that
    a leaf $\la{{\bf z}}$ near $\la{}$ in $\fg{\la{}}^{c}$ intersects $T'$ exactly
    \[ \sharp (\la{\bf z} \cap T') =  |\mathcal{H}_{\mathcal{F},\la{}} :   \mathcal{H}_{\mathcal{F},\la{}} [{\bf z}]    | =
    \frac{ |\mathcal{H}_{\mathcal{F},\la{}} :{(\mathcal{H}_{\mathcal{F},\la{}})}_0|}{ |\mathcal{H}_{\mathcal{F},\la{}} [{\bf z}]:{(\mathcal{H}_{\mathcal{F},\la{}})}_0 |} 
      = \]
    \[ \frac{ |\mathcal{H}_{\mathcal{F},\la{}} :{(\mathcal{H}_{\mathcal{F},\la{}})}_0|}{ |\mathcal{H}_{\mathcal{F},\la{}} ({\bf z}):{(\mathcal{H}_{\mathcal{F},\la{}})}_0 ({\bf z})|}   =
    \frac{ |\mathcal{H}_{\mathcal{F},\la{}} :{(\mathcal{H}_{\mathcal{F},\la{}})}_0|}{  |\mathcal{H}_{\mathcal{F},\la{{\bf z}}} :{(\mathcal{H}_{\mathcal{F},\la{{\bf z}}})}_0| }  \]
    times. Thus, the function \eqref{equ:cont_tr}, for $T'$, is constant in a neighborhood of $\la{}$ in $\fg{\la{}}^{c}$. 
    Since the function for $T$ is the function for $T'$ multiplied by 
    $\sharp (\la{} \cap T)$, the function \eqref{equ:cont_tr} is constant in a neighborhood of $\la{}$ in $\fg{\la{}}^{c}$.
    The conclusion for the function \eqref{equ:cont_vol} is derived from 
      \[ \lim_{{\bf z} \in \fg{\la{}}, \, {\bf z} \to {\bf z}_{0}} \frac{\mathrm{vol} (\la{{\bf z}})}{ \sharp (\la{\bf z} \cap T') } =   \mathrm{vol} (\la{}).  \]
     The map \eqref{equ:cont_vol_i} is constant by Stokes' theorem. 
     The K\"{a}hler case follows from applying \eqref{equ:cont_vol_i} to $\omega^{\dim ({\mathcal F})}$, where 
     $\omega$ is its K\"{a}hler form. 
\end{proof}
The next result is the analytic continuation version of Proposition \ref{pro:cont_vol}.
 \begin{cor}
    \label{cor:cont_vol}
    Consider a path  $\gamma:[0,1] \to U/ \mathcal{F}$ of compact leaves
    with constant eigenvalues
    and such that $ \mathcal{H}_{\mathcal{F}, \gamma(0)}$ is virtually solvable. 
    Then, the function
    \begin{equation}
    \label{equ:cont_vol_path}
     t \mapsto \mathrm{vol} (\gamma(t)) |\mathcal{H}_{\mathcal{F},\gamma(t)} :{(\mathcal{H}_{\mathcal{F},\gamma (t)})}_0| 
     \end{equation}
    is continuous in $[0,1]$ and, furthermore, constant  if $M$ is a K\"{a}hler manifold.
    Moreover, if $\omega$ is a closed $2 \dim (\mathcal{F})$-form defined in a neighborhood of $U$  in $M$, 
    we obtain that 
     \begin{equation}        
     \label{equ:cont_vol_path_i} 
     t \mapsto |\mathcal{H}_{\mathcal{F},\gamma(t)} :{(\mathcal{H}_{\mathcal{F},\gamma (t)})}_0|   \int_{\gamma(t)} \omega   
     \end{equation}
    is constant in $[0,1]$. Moreover, if $T$ is a smooth transverse section, that is  properly embedded in a neighborhood of $\gamma[0,1]$
    and $\gamma (t) \cap T \neq \emptyset$ for any $t \in [0,1]$, then  
     \begin{equation}        
     \label{equ:cont_vol_path_i} 
      t \mapsto   |\mathcal{H}_{\mathcal{F},\la{\gamma (t)}} :{(\mathcal{H}_{\mathcal{F},\la{\gamma (t)}})}_0| \sharp (\la{\gamma (t)} \cap T)
     \end{equation}
    is constant in $[0,1]$.
\end{cor}
\begin{proof}
    Note that 
    \[ \{ t \in [0,1] : \mathcal{H}_{\mathcal{F},\gamma(t)} \ \mathrm{is} \ \mathrm{virtually} \ \mathrm{solvable} \} \]
    is open and closed in $[0,1]$ by 
    Lemma \ref{lem:vs}. Thus, it is the whole $[0,1]$. 
    Now, the properties 
    are a consequence of 
    Proposition \ref{pro:cont_vol}.
\end{proof}
\begin{rem}
    \label{rem:weaver}
    Consider a 
    path  $\gamma:S^{1} \to M/\mathcal{F}$ of compact leaves. We remind the reader that $\gamma$
    is piecewise real analytic. Thus, 
    the set of points $t' \in S$ such that 
    \[ \lambda(t'): = \frac{\lim_{t \to t'+} \mathrm{vol} (\gamma(t))}{\lim_{t \to t'-} \mathrm{vol} (\gamma(t))} \]
    is different than $1$ is finite. The analogue set $S$ is always empty
    in the case of real codimension $2$ \cite{weaver:periodic} and this is the basis for one of the steps of 
    the Edwards-Millet-Sullivan proof of the periodic orbit conjecture for real codimension $2$ foliations \cite{Edwards-Millet-Sullivan}.
    
    Even if $S$ is not necessarily empty, let us explain that $\lambda$ is well-behaved in the complex analytic setting
    when $\gamma$ has constant eigenvalues and $ \mathcal{H}_{\mathcal{F},\gamma(1)}$ is virtually solvable.
    Consider $t_0, t_1, \hdots, t_m = t_0$ the points in $S^1 \setminus \lambda^{-1}(1)$
    in circular order. In order to prove the periodic orbit conjecture, it suffices to have 
    a transverse section $T$, satisfying the conditions in Corollary 
    \ref{cor:cont_vol}.
    A necessary condition for the existence of $T$ is
    \begin{equation}
    \label{equ:weak_weaver} 
    \lambda (t_0) \lambda (t_1) \hdots \lambda (t_{m-1}) = 1. 
    \end{equation} 
    The discontinuity points of $t \mapsto \mathrm{vol} (\gamma(t))$ correspond to the discontinuity points of 
    \[ t \mapsto|\mathcal{H}_{\mathcal{F},\gamma(t)} :{(\mathcal{H}_{\mathcal{F},\gamma (t)})}_0|   \]
    by Proposition \ref{pro:cont_vol}. 
    Define $k_{j} = |\mathcal{H}_{\mathcal{F},\gamma(t)} :{(\mathcal{H}_{\mathcal{F},\gamma (t)})}_0| $ for 
    $t$ in the arc $\gamma (t_j) \gamma(t_{j+1})$ for $0 \leq j < m$.
    Then we have
    \[ \lambda (t_0) \lambda (t_1) \hdots \lambda (t_{m-1}) = \frac{k_{m-1}}{k_0} \frac{k_0}{k_1} \hdots \frac{k_{m-2}}{k_{m-1}}=1   \]
    by Proposition \ref{pro:cont_vol}. Hence, Equation \eqref{equ:weak_weaver}  provides a weak Weaver 
    condition replacing $\lambda \equiv 1$.  Thus, the existence of a transverse section does not depend on ramification phenomena. 
 \end{rem}

\section{K\"{a}hler case}
   \label{sec:kahler}
   In this section we exploit the techniques developed in previous sections for regular holomorphic foliations 
   $\mathcal{F}$ defined  in a compact K\"{a}hler manifold $M$.  
   It is expected that the K\"{a}hler case has considerably simpler behavior than the general one 
   since the periodic orbit conjecture holds for holomorphic compact foliations in K\"{a}hler manifolds \cite{Edwards-Millet-Sullivan}.
   Indeed, we see that the  three types of continuity described in subsection \ref{subsec:cont_typ_tor}
   (lower semicontinuity, continuity of the torsion loci and continuity of the connected component of $\mathrm{id}$)
   are the main ingredients of Theorems \ref{thm:global_torsion}, \ref{thm:global_torsion2} and  \ref{thm:global_torsion3}
   respectively in which we show strong regularity properties of torsion loci. 
   We also profit from the control of the volume provided by the function \eqref{equ:cont_vol_path}
   in the K\"{a}hler case. 
   
   We show that irreducible global torsion loci are compact analytic sets (Theorem \ref{thm:global_torsion}),
   finiteness properties of the intersection graph of the family of  irreducible global torsion loci (Theorem \ref{thm:global_torsion2})
   and conditions guaranteeing that path-torsion loci are compact analytic sets  (Theorem \ref{thm:global_torsion3}).
   The next proposition and Remark \ref{rem:countable} imply Theorem \ref{thm:global_torsion}.

\begin{pro}
    \label{pro:global_torsion}
    Let $\F$ be a regular holomorphic foliation defined in
    a compact K\"{a}hler manifold $M$.  Then any global torsion locus $W$ of $\F$ is a v-bounded compact
    analytic set.
\end{pro}
\begin{proof}
    Let $\omega$ be the K\"{a}hler form and $p = \dim (\mathcal{F})$. 
    Consider $V \in \mathcal{J}_{\F}$ (cf. Definition \ref{def:jf}).
    By Stokes theorem, the volume 
    $\mathrm{vol}(\mathcal{L}):= \int_{\mathcal{L}} w^{p}$ of a leaf $\mathcal{L}$ is a constant $A_{V}$ for generic leaves 
    $\mathcal{L} \subset V$. Moreover, the construction implies that $A_{V}$ is a constant $A$ for all 
    $V' \in  \mathcal{J}_{\F}$ in the equivalence class of $V$. Thus, the volume of every leaf in 
    the irreducible global torsion locus $W$ containing $V$ is bounded by above by $A$. 
    Thus, $W$ is a compact analytic set by Proposition \ref{pro:bounded_analytic}.
    \end{proof}    
\begin{thm}
    \label{thm:global_torsion2}
    Let $\mathcal{F}$ be a regular holomorphic foliation defined in
    a compact K\"{a}hler manifold $M$. 
    Consider an irreducible global torsion locus $W$ of $\mathcal{F}$  that has constant eigenvalues. 
    Then  $W$ intersects finitely many irreducible  global torsion loci of $\mathcal{F}$.  
\end{thm}
\begin{proof}
    We have $W \subset \pa{\la{}}^{c}$ for any compact leaf $\la{} \subset W$
    by Remark \ref{rem:prop_cte}.  The constancy of eigenvalues along $W$ implies 
    continuity of $\fg{\mathcal L}$ along $W$ by Proposition \ref{pro:cont_dif}. 
    Therefore, fixed a leaf $\la{} \subset W$, 
    there are finitely many irreducible global torsion loci intersecting $W$ in a neighborhood of 
    $\la{}$ by Proposition \ref{pro:global_torsion2}. Since $W$ is compact by Theorem \ref{thm:global_torsion}, it
    intersects finitely many irreducible   
    global torsion loci of $\mathcal{F}$. 
\end{proof}
\begin{thm}
    \label{thm:global_torsion3}
    Let $\mathcal{L}$ be a compact leaf of a
    regular holomorphic foliation $\mathcal{F}$ defined in
    a compact K\"{a}hler manifold $M$ such that $\pa{\la{}} = \pa{\la{}}^{c}$ 
    and $\mathcal{H}_{\mathcal{F},\mathcal{L}}$ is virtually solvable. 
    Then  $\mathcal{P}_{\mathcal L}$ is a v-bounded finite union of irreducible global torsion loci of $\mathcal{F}$ 
    and in particular is a compact analytic set.      
\end{thm}
\begin{proof}
    We have that $\mathcal{H}_{\mathcal{F},\la{}'}$ is virtually solvable for any $\la{}' \subset \mathcal{P}_{\mathcal L}$
    by Lemma \ref{lem:vs} and a connectedness argument. We obtain
    \[ \mathrm{vol} (\mathcal{L}') |\mathcal{H}_{\mathcal{F},\mathcal{L}'} :{(\mathcal{H}_{\mathcal{F},\mathcal{L}'})}_0| = 
    \mathrm{vol} (\la{}) |\mathcal{H}_{\mathcal{F},\la{}} :{(\mathcal{H}_{\mathcal{F},\la{}})}_0| \]
    for any compact leaf $\mathcal{L}'$ in $\pa{\la{}}$ by Corollary \ref{cor:cont_vol}.
    This leads us to
     \[ \mathrm{vol} (\mathcal{L}') = 
    \mathrm{vol} (\mathcal{L}) 
    \frac{|\mathcal{H}_{\mathcal{F},\mathcal{L}} :{(\mathcal{H}_{\mathcal{F},\mathcal{L}})}_0|}{|\mathcal{H}_{\mathcal{F},\mathcal{L}'} :{(\mathcal{H}_{\mathcal{F},\mathcal{L}'})}_0|} \leq 
     \mathrm{vol} (\mathcal{L})  |\mathcal{H}_{\mathcal{F},\mathcal{L}} :{(\mathcal{H}_{\mathcal{F},\mathcal{L}})}_0| \]
    for any leaf $\mathcal{L}' \subset \mathcal{P}_{\mathcal L}$.
    Thus $\mathcal{P}_{\mathcal L}$ is  v-bounded and in particular a compact analytic set by 
    Corollary \ref{cor:bounded_analytic_tp}. Notice that there are finitely many irreducible global torsion loci intersecting 
    a small neighborhood of $\la{}'$ in   $\mathcal{P}_{\mathcal L}$  for any leaf $\la{}' \subset  \mathcal{P}_{\mathcal L}$. 
    Since  $\mathcal{P}_{\mathcal L}$ is compact, it contains finitely many irreducible global torsion loci.
    %
    %
\end{proof}
\begin{defi}
    \label{def:set_compact_leaves}
    Given a foliation $\F$, we denote by $\mathfrak{C}_{\F}$ the set consisting of its compact leaves.
\end{defi}
\begin{rem}
    \label{rem:path-connected}
    Let $\mathcal{F}$ be a regular foliation defined in a compact K\"{a}hler manifold. 
    Suppose that $\fg{\la{}} = \fg{\la{}}^{c}$ 
    and $\mathcal{H}_{\mathcal{F},\la{}}$ is virtually solvable for any 
    compact leaf $\la{}{}$.
    Then $\mathfrak{C}_{\F}$ is a countable union of disjoint closed analytic sets of the form 
    $\mathcal{P}_{\mathcal L}$ by Remark \ref{rem:countable} and Theorem \ref{thm:global_torsion3}.
    Given any path $\gamma: [0,1] \to \mathfrak{C}_{\F}$, we have that $[0,1]$ is a countable union of disjoint closed sets of the form 
    $\gamma^{-1} (\mathcal{P}_{\mathcal L})$. Sierpi\'nski's theorem asserts that $\gamma [0,1]$ is contained in some 
    $\mathcal{P}_{\mathcal{L}_0}$. As a consequence, the sets of the form $\mathcal{P}_{\mathcal L}$ are the path-connected components
    of $\mathfrak{C}_{\F}$. 
\end{rem}

 \section{Closed leaves foliations} 
 \label{sec:closed_leaves}
 Closed leaves foliations (Definition \ref{def:closed_leaves}) are interesting 
 because they satisfy the strongest hypotheses on continuity of the torsion loci in this paper. 
 \begin{pro}
    \label{pro:closed}
     Let $\mathcal{L}$ be a compact leaf of a
    regular holomorphic foliation $\mathcal{F}$. Suppose that $(\mathcal{F}, \la{})$ is a closed leaves foliation.
    Then $\mathcal{H}_{\F, \la{}}$ has finite orbits and is virtually solvable, $\fg{\la{}}$ has constant eigenvalues and
    $\dim (\fg{\la{}}) > \dim (\mathcal{F})$.
 \end{pro}
 \begin{proof}
     The group $\mathcal{H}_{\F, \la{},T, {\bf z}_0}$ has finite orbits by Proposition \ref{pro:closed_iff_finite}
     and hence it is virtually solvable \cite[Theorem 3]{JR:stability_closed_leaves}.
     
     Consider a pseudogroup $\mathcal{G}$ in $T$ with finite orbits and $\mathcal{G}_{{\bf z}_0} = \mathcal{H}_{\F, \la{}}$.
     Given an element $\phi: U \to V$ of $\mathcal{G}$ and ${\bf z}_1 \in \fix (\phi)$, 
     we have that $\spec (D_{{\bf z}_1} \phi) \subset S^{1}$ since otherwise $\mathcal{G}$ does not have finite orbits
     by the stable manifold theorem   (cf. \cite[p. 26]{Ruelle} \cite[p. 107]{Ilya-Yako}). 
     Since holomorphic functions whose image is contained in $S^{1}$ are constant, we deduce
     that $\mathcal{H}_{\F, \la{}}$ has constant eigenvalues at $\fg{\mathcal{H}_{\F, \la{}}}$. 
     Therefore, $\fg{\la{}}$ has constant eigenvalues by definition. 
     
     The finite orbits property implies $\dim (\fg{\mathcal{H}_{\F, \la{}}}) \geq 1$ \cite[Theorem 4]{JR:stability_closed_leaves}.
     In particular, we obtain  $\dim (\fg{\la{}}) = \dim (\mathcal{F}) +  \dim (\fg{\mathcal{H}_{\F, \la{}}}) > \dim (\mathcal{F})$.
\end{proof}    
    We are going to combine the K\"{a}hler setting with closed leaves to obtain non-trivial  analytic torsion loci. 
    Next, let us show Theorem \ref{thm:global_torsion_cl} in the introduction.  
\begin{proof}[Proof of Theorem \ref{thm:global_torsion_cl}]
    Since $(\mathcal{F}, \la{})$ is a closed leaves foliation, we have $\dim (\tl{\la{}}) > \dim (\mathcal{F})$
    and  $(\tl{\la{}}, \la{})$ has constant eigenvalues  (Proposition \ref{pro:closed}). The results follow from 
    Proposition \ref{pro:global_torsion} and  Theorem \ref{thm:global_torsion2}.  
\end{proof}  
    Theorem \ref{thm:global_torsion_cl} generalizes \cite[Theorem 2]{JR:stability_closed_leaves} for the case of regular foliations replacing
    a projective ambient manifold with a K\"{a}hler manifold.
    Moreover, we obtain a much stronger result if we have closed leaves everywhere.  
    Let us show Theorem  \ref{thm:global_torsion_cl2} in the introduction.
\begin{proof}[Proof of Theorem \ref{thm:global_torsion_cl2}]
   Since $(\mathcal{F}, \la{})$ has closed leaves, $\fg{\la{}}$ has constant eigenvalues and 
   $\mathcal{H}_{\mathcal{F},\mathcal{L}}$ is virtually solvable for any compact leaf $\la{}$  (Proposition \ref{pro:closed}).
   Thus $\pa{\la{}}$ is compact analytic
   and a finite union of irreducible global torsion loci such that $\F_{\pa{\la{}}}$ is stable and $\dim (\pa{\la{}}) > \dim (\F)$ 
   for any compact leaf $\la{}$ by 
   Theorems \ref{thm:global_torsion_cl} and \ref{thm:global_torsion3}. 
   Moreover, there are countably many path-torsion loci of compact leaves by Remark \ref{rem:countable}.
    Hence the path-torsion loci are the path-connected components of  
    $\mathfrak{C}_{\F}$ by Remark  \ref{rem:path-connected}.   
\end{proof}

\section{Compact leaves foliations}
\label{sec:compact}
We apply our techniques to holomorphic compact foliations $\F$. They are specially fruitful in the codimension $2$ case where
we show that there exists a compact analytic  invariant set $V$ of codimension at most $1$ consisting of compact stable leaves.  
The main idea behind the proof is that if there is a holomorphic compact foliation $\F$ that is counterexample to the periodic
orbit conjecture then we can find an analytic invariant set $K_{\F}$ in whose neighborhood we obtain 
analytic versions of the moving leaf lemma in \cite{Edwards-Millet-Sullivan} (Lemmas \ref{lem:moving_u} and 
\ref{lem:moving_b}). Such results imply that there is no smooth properly embedded transverse section $T$ in a neighborhood of 
$K_{\F}$ intersecting all leaves of $K_{\F}$. The obstruction for the existence of $T$ can be, a priori, of two types:
\begin{itemize}
\item ramification phenomena (excluded by Remark \ref{rem:weaver}) or
\item the leaf space $K_{\F}/\F$ has a compact irreducible component (providing $V$). 
\end{itemize}
We initiate this section with a description of some fundamental properties of the so called {\it bad set} 
(subsection \ref{subsec:bad}). The definition of $K_{\F}$ is divided in two cases, that are treated in 
subsections  \ref{subsec:bad} and \ref{subsec:minimal}. The analytic moving leaf lemmas are stated and proved in 
subsection \ref{subsec:moving_leaf}. 
We obtain homological properties of $K_{\F}$ in subsection \ref{subsec:homological}
 whereas we prove the main result in subsection \ref{subsec:cod2}.

\subsection{Properties of the bad set}
\label{subsec:bad}
 \begin{defi}
      Let $K'$ be a compact $\F$-invariant set. 
      The {\it bad set} $\mathcal{B}_{K', \F}$ of $\F$ in $K'$ consists of the points ${\bf z} \in K'$ such that 
      the leaf volume is not locally bounded in a neighborhood of $\la{\bf z}$ in $K'$.
      We  say that  $\mathcal{B}_{\F} = \mathcal{B}_{M, \F}$ is {\it the bad set of} $\F$.
 \end{defi}
 \begin{rem}
     By construction $\mathcal{B}_{K', \F}$ is a closed set.  Since the leaf volume is lower semicontinuous,
     the set
     $F_m = \{ {\bf z} \in K' : \mathrm{vol} (\la{\bf z}) \leq m \}$ is a closed subset of $K'$ for any $m \in \nn$.
     The Baire category theorem implies that there is a set $F_m$ that has non-empty interior in $K'$ and 
     hence  $\mathcal{B}_{K', \F} \neq K'$.
 \end{rem}
 \begin{rem}
     The periodic orbit conjecture states that the leaf volume is uniformly bounded, i.e. $M \in \mathcal{K}_{\F, b}$
     (or equivalently $\mathcal{B}_{\F}  = \emptyset$).
 \end{rem}
 Since we are going to consider limits of compact leaves, it is handy to use the Hausdorff topology on the compact
 subsets of a metric space. 
 \begin{defi}
     Given a set $S$  in a metric space $M$ and $\epsilon \in \R^{+}$, we define $B(C, \epsilon)$ as 
     the union of the open ball $B({\bf z}, \epsilon)$ for ${\bf z} \in S$.
 \end{defi}
 \begin{defi}
     Given compact subsets $K, K'$ of a metric space $M$, we define the Hausdorff distance $d_{H} (K, K')$ as the infimum 
     of $\delta >0$ such that $K \subset B(K', \delta)$ and $K' \subset B(K,\delta)$.
 \end{defi}
 \begin{rem}
     \label{rem:hausdorff}
     Let $M$ be a compact metric space and consider the space $H(M)$ consisting of the compact subsets of $M$.
     Then $(H(M), d_{H})$ is a compact metric space \cite[Theorem 4.13, p. 59]{Nadler:continuum}. 
     Moreover, in such a case, the subset of $H(M)$ consisting of continua (compact connected sets) is also compact
     \cite[Theorem 4.17, p. 61]{Nadler:continuum}.
\end{rem}
The connected components of the bad set are stable. 
 \begin{lemma}
     \label{lem:bad_set_stable}
     Let $C$ be a connected component of the bad set $\mathcal{B}_{\F}$ of a holomorphic compact foliation $\F$.
     Then it has a neighborhood system of invariant continua. 
 \end{lemma}
  \begin{proof}
    The idea is considering  
    \[ K_{\epsilon} =\overline{ \{ {\bf z} \in M : \la{\bf z} \cap B(C, \epsilon) \neq \emptyset \} } \]
    for $\epsilon >0$. Since $C$ and $B(C,\epsilon)$ are connected, $K_{\epsilon}$ is a continuum.
    So, ${(K_{\epsilon})}_{\epsilon >0}$ is the desired neighborhood system unless there exists 
    some $\delta>0$ and a sequence ${(\la{m})}_{m \in \nn}$ such that 
    $\la{m} \cap B(C, 1/m) \neq \emptyset$ and  $\la{m} \setminus  B(C, \delta) \neq \emptyset$
    for any $m \in \nn$. This implies $\lim_{m \to \infty} \mathrm{vol} (\la{m}) = \infty$
    since $C$ is invariant.
    Up to consider a subsequence, ${(\la{m})}_{m \in \nn}$ converges to a $\F$-invariant continuum $K$
    by Remark \ref{rem:hausdorff}. 
    By construction we have $K \cap C \neq \emptyset$ and $K   \setminus  B(C, \delta) \neq \emptyset$.
    Moreover, $\lim_{m \to \infty} \mathrm{vol} (\la{m}) = \infty$ implies $K \subset \mathcal{B}_{\F}$.
    Therefore, $C \cup K$ is a $\F$-invariant continuum in $\mathcal{B}_{\F}$ strictly larger than $C$, contradicting that 
    $C$ is a connected component of $\mathcal{B}_{\F}$.
 \end{proof}
     The connected components of the bad set can be v-bounded or v-unbounded. 
     The bounded case is particularly simple. 
 \begin{pro}
     \label{pro:bad_set_ana}
     Let $C$ be a v-bounded connected component of the bad set $\mathcal{B}_{\F}$ of a holomorphic 
     compact foliation $\F$. Then $C$ is a closed analytic set such that $\dim (C) > \dim (\F)$.
 \end{pro}
 \begin{proof}
     We have $\pa{\la{}}^{c} = \pa{\la{}}$ for any leaf $\la{}$ of $\F$  by Proposition \ref{pro:closed} and Remark \ref{rem:com_clo}.
     The continuity of the torsion loci (Proposition \ref{pro:cont_dif}) implies that if $\la{} \subset \mathcal{B}_{\F}$ then
     $\pa{\la{}} \subset \mathcal{B}_{\F}$. Thus $\la{} \subset C$ implies  $\pa{\la{}} \subset C$. 
     Moreover if $\pa{\la{}}$ is v-bounded, we obtain that it is closed by Corollary  \ref{cor:bounded_analytic_tp}.
     Since $C$ is v-bounded, it is a countable union (Remark \ref{rem:countable})
     of pairwise disjoint closed sets of the form $\pa{\la{}}$. 
     Sierpi\'nski's theorem implies that $C = \pa{\la{}}$ for some $\la{} \subset C$ and hence $C$ is a closed analytic set
     with $\dim (C) = \dim (\pa{\la{}}) > \dim (\F)$ by Proposition \ref{pro:closed}.
 \end{proof}
We want to find $K_{\F} \in K_{\F,b}$ in whose neighborhood we will obtain analytic versions of the moving leaf lemma. 
We have to study two cases that are described in the next result. 
 \begin{pro}
     \label{pro:dic_kf}
     Let $\F$ be a holomorphic compact foliation with  $M \not \in \mathcal{K}_{\F, b}$. 
     Consider a connected component $C$ of $\mathcal{B}_{\F}$. 
     Then either 
     \begin{itemize}
         \item there exists ${(K_n)}_{n \in \nn}$ in $\mathcal{K}_{\F} \setminus \mathcal{K}_{\F, b}$
         such that $K_{\mathcal F}:=\cap_{n=1}^{\infty} K_n \in  \mathcal{K}_{\F, b}$ and 
         $K_{\F} \subset C$ or 
         \item there exists a minimal $K'$ in $\mathcal{K}_{\F} \setminus \mathcal{K}_{\F, b}$ with $K' \subset C$.
     \end{itemize}
 \end{pro}
 \begin{proof}
     Suppose that $C$ is a v-bounded connected component of the bad set. Then there exists a sequence ${(K_n)}_{n \in \nn}$ 
     in $\mathcal{K}_{\F} \setminus \mathcal{K}_{\F, b}$ such that $C = \cap_{n=1}^{\infty} K_n$  by Lemma \ref{lem:bad_set_stable}.
     We can define $K_{\F} = C$.
     
     Suppose that $C$ is a v-unbounded connected component of the bad set. Consider the order given in 
     $\mathcal{K}_{\F}^{C}:= \{ K \in \mathcal{K}_{\F} : K \subset C \}$ 
     by the reverse inclusion. Since $C \in \mathcal{K}_{\F}^{C} \setminus \mathcal{K}_{\F, b}$, the set 
     $\mathcal{K}_{\F}^{C} \setminus \mathcal{K}_{\F, b}$ is non-empty.
     Assume the first item does not hold for any sequence in $\mathcal{K}_{\F}^{C} \setminus \mathcal{K}_{\F, b}$. 
     Then the conditions in Zorn's lemma for $\mathcal{K}_{\F}^{C}  \setminus \mathcal{K}_{\F, b}$ hold and there is
     a maximal element for the reverse inclusion.
 \end{proof}
 \subsection{The minimal case}
 \label{subsec:minimal}
 We already defined  $K_{\F} \in  \mathcal{K}_{\F, b}$ for the first case in Proposition \ref{pro:dic_kf}.
 This subsection deals with the (minimal) second case.  
 \begin{defi}
    \label{def:minimal}
    Let $K'$ be a minimal element of $\mathcal{K}_{\F} \setminus \mathcal{K}_{\F, b}$.
    Consider a sequence ${(U_n)}_{n \in \nn}$ of open neighborhoods of $K'$ such that 
    $\partial{U_n}$ is real analytic and $\overline{U_{n+1}} \subset U_n$ for any $n \in \nn$
    and $\cap_{n=1}^{\infty} \overline{U_n} = K'$. Let ${(a_n)}_{n \in \nn}$ an increasing sequence in $\nn$
    such that $B(K', a_{n}^{-1}) \subset U_n$. 
    Consider a leaf $\la{}$ of $\F$ contained in $K'$.
    We define 
    $\pa{n, \la{}}$ as the set of leaves $\la{}'$ in $K'$ such that there exists a path $\gamma:[0,1] \to M/\F$
    of compact leaves in $U_n$ and $0=t_0 < t_1 < \hdots < t_m$ such that
    \begin{itemize}
        \item  $\gamma (0) = \la{}$, $\gamma (1) = \la{}'$ and  $\gamma (t_j) \subset K'$ for any $0< j < m$;
        \item $\max (d_{H} (\gamma(t), \gamma (t_j)), d_{H} (\gamma(t), \gamma (t_{j+1}))) < a_{n}^{-1}$ for all $j < m$ and  $t \in [t_j, t_{j+1}]$,
    \end{itemize}
    where $d_{H}$ is the Hausdorff metric on compact subsets of $M$.
\end{defi}
    \begin{rem}
         \label{rem:count_pn}
         The family ${\{\pa{n, \la{}}\}}_{\la{} \subset K'}$ partitions $K'$ or, equivalently, defines an equivalence relation ${\pa{}}_{n}$. 
         Note that $(\fg{\la{}} \cap K',\la{}) \subset (\pa{n, \la{}},\la{})$ for all compact leaves $\la{} \subset K'$ and $n \in \nn$.
         Thus, the equivalence relation ${\pa{}}_{n}$ has countably many classes by Remark \ref{rem:countable}.
    \end{rem}  
    \begin{rem}
       \label{rem:tree}
       It is clear that $\pa{n+1, \la{}} \subset \pa{n, \la{}}$ for all leaves $\la{} \subset K'$ and $n \in \nn$.
    \end{rem}
    We would like to find $\pa{\la{}}$ in $K'$ that is v-unbounded but this is not a natural goal since the 
    nature of $K'$ could be very complicated. In order to bypass this issue, 
    we work with the equivalence relations ${\pa{}}_{n}$ that are simple in view of Remark \ref{rem:count_pn}
    and are defined in the sets of a neighborhood system of $K'$. In this setting we obtain    the next result. 
    \begin{lemma}
        \label{lem:tree}
        Let $K'$ be a minimal element of $\mathcal{K}_{\F} \setminus \mathcal{K}_{\F, b}$.
        Then there exists a sequence ${\{ \la{m} \}}_{m \in \nn}$ of leaves in $K'$ such that 
        $\lim_{m \to \infty} \mathrm{vol} (\la{m}) =\infty$,
        \begin{itemize}
            \item $\pa{m+1, \la{m+1}} \subset \pa{m, \la{m}}$ for any $m \in \nn$ and 
            \item $\pa{m, \la{m}} \cap K'$ is v-unbounded for any $m \in \nn$.
        \end{itemize}
    \end{lemma}
    \begin{proof}
       Let us build a tree. The vertices of the tree are $K'$ and sets of the form $\pa{m, \la{}} \cap K'$, where
       $\la{} \subset K'$ and $m \in \nn$. 
       The root is $K'$ and its sons are the sets of the form $\pa{1, \la{}}\cap K'$, where
       $\la{} \subset K'$. Given a vertex $\pa{m, \la{}} \cap K'$, it is terminal (no descendancy) if 
       $\pa{m, \la{}}\cap K'$ is v-bounded. Otherwise, its sons are the set of the form $\pa{m+1,\la{}'} \cap K'$, 
       where $\la{}' \subset \pa{m,\la{}} \cap K'$.
       Notice that if a vertex $\pa{m, \la{}} \cap K'$ is v-bounded, it is compact by Lemma \ref{lem:unif_vol} and 
       Remark \ref{rem:count_pn}.
       
       The conclusion is equivalent to the existence of an infinite branch. Suppose, aiming at contradiction, that there is no 
       infinite branch. Therefore,  
       $K'$ is a union of the terminal vertices, i.e. a countable disjoint union of closed sets. 
       By Sierpi\'nski's theorem, it coincides with a terminal vertex, and so $K'$ is v-bounded, contradicting the hypothesis.
       
       Consider an infinite branch ${(\pa{m, \la{m}} \cap K')}_{m \in \N}$. 
        Since any $\pa{m, \la{m}} \cap K'$ is v-unbounded, we can suppose 
       $\lim_{m \to \infty} \mathrm{vol} (\la{m}) =\infty$ up to consider other representatives in the classes $\pa{m, \la{m}} \cap K'$.
   \end{proof}
       Finally, let us define   $K_{\F} \in  \mathcal{K}_{\F, b}$.
  \begin{defi}     
       \label{def:kf}
       Suppose that we are in the second case in  Proposition \ref{pro:dic_kf}.
        Consider the sequence ${\{ \la{m} \}}_{m \in \nn}$ of leaves in $K'$ in Lemma \ref{lem:tree}. 
       Up to consider a subsequence, we have that $K_0 : = \lim_{\to \infty} \la{m}$ exists and 
       is an invariant continuum contained in $\mathcal{B}_{K', \F}$.
       We define $K_{\mathcal F}$ as the connected component of $\mathcal{B}_{K', \F}$  containing $K_0$.
  \end{defi}     
  \begin{rem}
       \label{rem:def_kf}
       $K_{\mathcal F}$ (Definition \ref{def:kf})  is a continuum and
       $K_0 \subset K_{\mathcal F} \subset\mathcal{B}_{K', \F}\varsubsetneq K'$. 
       Moreover, it belongs to $\mathcal{K}_{\F, b}$ since $K'$ is minimal in 
       $\mathcal{K}_{\F} \setminus \mathcal{K}_{\F, b}$ and $K_{\F}  \varsubsetneq K'$. 
  \end{rem}
       We have defined $K_{\F} \in  \mathcal{K}_{\F, b}$ in both cases described in Proposition \ref{pro:dic_kf}.
       Let us remark that, a priori, we can have several possible choices of $K_{\F}$.
  \begin{rem}
       \label{rem:k_c}
       Consider a connected component $C$ of $\mathcal{B}_{\F}$.
       We can choose $K_{\F} \in  \mathcal{K}_{\F, b}$ with $K_{\F} \subset C$. 
       Indeed, in the former case of Proposition \ref{pro:dic_kf} we can choose $K_{\F} \subset C$, whereas
       we can choose  $K_{\F} \subset K' \subset C$ in the latter case by Remark \ref{rem:def_kf}.    
  \end{rem}
  Let us see that $K_{\F}$ has an analytic-like nature. 
  \begin{rem}
      \label{rem:cont_in_ana} 
      $K_{\F}$ is contained  in a $\F$-invariant  v-bounded connected analytic subset $Z$ of $M$. 
      Indeed, $Z$ can be obtained as a finite union of representatives $Z_{\la{}}$ of germs $\fg{\la{}}$ for leaves 
      $\la{} \subset K_{\F}$ and thus $Z$ is contained in a path-torsion locus.  
      We can assume that $Z$ is contained in a small neighborhood of $K_{\F}$.
  \end{rem}         
  \subsection{Analytic moving leaf lemmas}
  \label{subsec:moving_leaf}
        Assume $\mathcal{B}_{\F}  \neq \emptyset$.
         A v-unbounded analytic family of leaves is just a v-unbounded path-torsion locus. 
         We find such families in any neighborhood of $K_{\F}$ in this subsection.
        Let us fix an open neighborhood $U$ of $K_{\mathcal F}$ such that $\partial U$ is real analytic.
        Let us begin with the minimal case. 
   \begin{lemma}
       \label{lem:moving_u}
       Let $K'$ be a minimal element of $\mathcal{K}_{\F} \setminus \mathcal{K}_{\F, b}$. 
       Consider an open neighborhood $U$ of $K_{\mathcal F}$ such that $\partial U$ is real analytic.
       Then there exists a subsequence
       of ${\{ \la{m} \}}_{m \in \nn}$  that is contained in $\pa{\overline{U}, \la{0}}$ for some $\la{0} \subset K'$, 
       where  ${\{ \la{m} \}}_{m \in \nn}$ is the sequence in Definition \ref{def:kf}.
       In particular, $\pa{\overline{U}, \la{0}}$ is v-unbounded.
   \end{lemma}
   \begin{proof}
       Consider the notations in Definition \ref{def:minimal}.
       We can assume $\la{m} \subset U$ for any $m \in \nn$.
       Fix $m \in \nn$. If $\la{k} \in \pa{\overline{U}, \la{m}}$ for any $k >>1$ then we are done. 
       So we can assume that there exists $\la{k_m}$, with $k_m > m$, such that $\la{k_m} \not \in \pa{\overline{U}, \la{m}}$
       for any $m \in \N$.
       Since $\la{k_m} \subset  \pa{m, \la{m}} \cap K'$, there exists  a path $\gamma_m :[0,1] \to M/\F$ of compact leaves from  
       $\gamma_{m} (0) = \la{k_m}$ to $\gamma_{m} (1) = \la{m}$ such that 
       \begin{equation}
       \label{equ:gap}
        \gamma_m [0,1] \subset B(\{ \gamma(t) : t \in [0,1] \, \mathrm{and} \ \gamma (t) \subset K' \},  a_m^{-1} ), 
        \end{equation}
        where the ball is considered in the Hausdorff metric.
       Now, $\la{k_m} \not \in \pa{\overline{U}, \la{m}}$ implies that there exists $t_m \in (0,1]$ such that 
       $\gamma(t) \subset U$ for $t \in [0,t_m)$ and $\gamma_m (t_m) \cap \partial U \neq \emptyset$.

       Suppose that ${(\min_{t \in [0,t_m]} \mathrm{vol} (\gamma_m(t)))}_{m \in \nn}$ does not converge to $\infty$. 
       Up to consider a subsequence, there exists ${\{ \la{m}' \}}_{m \in \nn}$
       such that $\la{m}' \in \gamma_m [0,t_m]$ for any $m \in \nn$ and ${(\mathrm{vol}(\la{m}'))}_{m \in \nn}$ is bounded.
       The limit $\la{0} = \lim_{m \to \infty} \la{m}'$ exists by Bishop's theorem
       and is contained in $K'$ by Property \eqref{equ:gap}.
       Moreover, given a representative $W$ of $\fg{\la{0}}$, we have 
       $\la{m}' \subset W$ for any $m >>1$ by Lemma \ref{lem:unif_vol}. 
       Since $(\cup_{\la{}' \subset \fg{\la{0}}  \cap \overline{U}} \la{}', \la{0})$ 
       is subanalytic by Proposition \ref{pro:subanalytic} and hence path connected, 
       it follows that $\la{k_m}$  is contained in $\pa{\overline{U}, \la{0}}$ for any $m >>1$.
       
       Up to consider a subsequence, 
       $\hat{K}:=\lim_{m \to \infty} \gamma_m [0,t_m]$ exists in the Hausdorff topology and satisfies $\hat{K} \cap \partial U \neq \emptyset$.
       Let us show that ${(\min_{t \in [0,t_r]} \mathrm{vol} (\gamma_r(t)))}_{r \in \nn}$ does not converge to $\infty$. 
       Otherwise, Property \eqref{equ:gap} implies that $\hat{K}$ is an invariant continuum contained in 
       $\mathcal{B}_{K', \F}$ and 
       furthermore, it contains $K_0$ by construction. Therefore $\hat{K}$ is contained in $K_{\mathcal F}$ but this contradicts 
       $\hat{K} \cap \partial U \neq \emptyset$.       
   \end{proof}    
   The analytic moving leaf lemma for the remaining case is simpler. 
    \begin{lemma}
        \label{lem:moving_b}
         Assume that there exists a sequence ${(K_n)}_{n \in \nn}$ in $\mathcal{K}_{\F} \setminus \mathcal{K}_{\F, b}$
         such that $K_{\mathcal F}:=\cap_{n=1}^{\infty} K_n \in  \mathcal{K}_{\F, b}$. Consider an open neighborhood $U$ of $K$
         such that $\partial U$ is real analytic. Then, for any $m>>1$, there exists $\la{m} \subset K_m$ such that 
         $\pa{\overline{U}, \la{m}}$ is v-unbounded. 
 \end{lemma}
 \begin{proof}
      Consider $m>>1$ with $K_m \subset U$.
      Let $\la{}$ be a compact leaf contained in $K_m$
      such that $\pa{\overline{U}, \la{}}$ is v-bounded. We deduce that  
      $\pa{\overline{U}, \la{}}$ is a compact subanalytic set
      by Corollary \ref{cor:bounded_analytic_pul}.
      
      Suppose, aiming at contradiction, that $\pa{\overline{U}, \la{}}$ is v-bounded for any compact leaf $\la{} \subset K_m$.
      Then  $K_m$ is a countable disjoint union of closed subsets of the form 
      $K_m \cap \pa{\overline{U}, \la{}'}$ and hence $K_m$ coincides with one of them by Sierpi\'nski's theorem.
      This contradicts that $K_m$ is v-unbounded. 
 \end{proof}
 
 \subsection{Homological properties of $K_{\F}$}  
 \label{subsec:homological}
     Given a holomorphic compact foliation $\F$ with $\mathcal{B}_{\F} \neq \emptyset$, 
     we obtained analytic moving leaf lemmas in a neighborhood of a $\F$-invariant  v-bounded 
     analytic set $Z$ (Remark \ref{rem:cont_in_ana}). In the spirit of 
     \cite{Edwards-Millet-Sullivan}, we see that this imposes strong homological constraints on 
     $K_{\F}$.

  \begin{pro}
      \label{pro:zero}
      Let $\mathcal{F}$ be a holomorphic compact foliation with $M \not \in \mathcal{K}_{\F, b}$.
      Then there is no $2 \dim (\F)$-form defined in a neighborhood of $K_{\F}$
      with  $\int_{\la{0}} \omega \neq 0$ for some  
      leaf $\la{0} \subset K_{\F}$.
      In particular,  all leaves of $\mathcal{F}$ in $K_{\F}$ have zero Euler characteristic. 
      Moreover, given a connected component $C$ of $\mathcal{B}_{\F}$, we can choose $K_{\F} \subset C$.
 \end{pro}  
 \begin{proof}
      The last property is a consequence of Remark \ref{rem:k_c}.
      
      Suppose, aiming at a contradiction, that such a $\omega$ and $\la{0}$ exist. We can suppose 
      $\int_{\la{0}} \omega > 0$ up to replace $\omega$ with $-\omega$ if necessary. 
      Let us show that all leaves $\la{}$ in $K_{\F}$ satisfy $\int_{\la{}} \omega > 0$.
      Consider the $\F$-invariant v-bounded analytic set $Z$ that contains $K_{\F}$ provided by Remark \ref{rem:cont_in_ana}.
      Moreover, $Z$ is contained in the path-torsion locus $\pa{\la{0}}$.
      Notice that the sign of $\int_{\la{}} \omega$ is constant for the leaves in $\pa{\la{0}}$ by Stokes' theorem
      since there is a covering map $\la{}' \to \la{}$ in $\fg{\la{}}$ for any leaf $\la{}$ 
      by the local stability theorem.
      
      Assume that we are in the first case in Proposition \ref{pro:dic_kf}. Consider an open neighborhood $U_m$ of 
      $K_{\F}$ such that $\partial U_m$ is real analytic and $U_m \subset B(K_{\F}, 1/m)$ for $m \in \nn$.
      We can suppose that $\omega$ is defined in a neighborhood of $\overline{U}_m$ for any $m \in \nn$.
      There exists a leaf $\la{m}'$ contained in $\overline{U}_m$ such that $\pa{\overline{U}_m,\la{m}'}$
      is v-unbounded by Lemma \ref{lem:moving_b}. Any leaf $\la{}  \subset \pa{\overline{U}_m,\la{m}'}$
      satisfies
      \begin{equation}
      \label{equ:int_b}
         \left| \int_{\la{}} \omega \right| =  
      \frac{|\mathcal{H}_{\mathcal{F}, \la{m}'} :{(\mathcal{H}_{\mathcal{F},\la{m}'})}_0|}{|\mathcal{H}_{\mathcal{F},\mathcal{L}} :{(\mathcal{H}_{\mathcal{F},\mathcal{L}})}_0|} 
      \left| \int_{\la{m}'} \omega \right| \leq
      |\mathcal{H}_{\mathcal{F},\la{m}'} :{(\mathcal{H}_{\mathcal{F},\la{m}'})}_0|    \left| \int_{\la{m}'} \omega \right|
      \end{equation}
      by Corollary \ref{cor:cont_vol}. Since  $\pa{\overline{U}_m,\la{m}'}$ is v-unbounded, there exists 
      a leaf $\la{m} \subset \pa{\overline{U}_m,\la{m}'}$ such that 
      $\mathrm{vol} (\la{m})^{-1} \left| \int_{\la{m}} \omega \right| < 1/m$
      for $m \in \nn$. Up to consider a subsequence of ${\{ \la{m} \}}_{m \in \nn}$ , we obtain that  $\lim_{\to \infty} \la{m}$ exists,
      is contained in $K_{\F}$ and 
      \begin{equation}
      \label{equ:int_vol}
       \lim_{m \to \infty} \frac{1}{\mathrm{vol}(\la{m})} \int_{\la{m}} \omega =0 . 
       \end{equation}
       
       Now, assume that we are in the second case in Proposition \ref{pro:dic_kf}.
      Consider an open neighborhood $U$ of $K_{\F}$ such that $\omega$ is defined in a neighborhood of $\overline{U}$
      and with real analytic boundary.    Let us apply Lemma \ref{lem:moving_u}.
      We obtain a sequence  ${\{ \la{m} \}}_{m \in \nn}$  that is contained in some $\pa{\overline{U}, \la{0}}$
      and such that  $\lim_{m \to \infty} \mathrm{vol} (\la{m}) =\infty$ and $ \lim_{\to \infty} \la{m}$ exists and
      is contained in $K_{\F}$. So the integrals $\int_{\la{m}} \omega$ are uniformly bounded for $m \in \nn$
      by Equation \eqref{equ:int_b} in which we replace $\la{}$ with $\la{m}$ and $\la{m}'$ with $\la{0}$.
      Thus Equation \eqref{equ:int_vol} holds.

      Now we follow the method in \cite{Edwards-Millet-Sullivan}. The integration current $\frac{1}{\mathrm{vol} (\la{m})} \la{m}$
      converges, up to considering a subsequence, to a non-trivial foliated current $\mathcal{C}$ whose support is contained in $K_{\F}$. 
      By construction, we obtain 
      \[ C(\omega) =    \lim_{m \to \infty} \frac{1}{\mathrm{vol}(\la{m})} \int_{\la{m}} \omega =0 . \]
      On the other hand, since $\int_{\la{}} \omega >0$ for any leaf $\la{}$ contained in the support, we obtain $C(\omega)>0$, 
      a contradiction.
      
       Let us show that all leaves in $K_{\F}$ have zero Euler characteristic.
      Consider the Euler class $e \in H^{\dim (\F)} (M)$
      of the tangent vector bundle $T_{\F}$ to the foliation. The restriction to a leaf $\la{}$ is the tangent space $T_{\la{}}$
      and hence $\int_{\la{}} e$ is the Euler characteristic of $\la{}$. So, by applying the previous discussion to $e$,
      we deduce that all leaves in $K_{\F}$ have vanishing Euler characteristic.
 \end{proof}
  \begin{cor}
      \label{cor:zero}
      Let $\mathcal{F}$ be a holomorphic compact foliation such that $\mathcal{B}_{\F}$ has a v-bounded connected component $C$. 
      Then $C$ is a compact analytic set consisting of leaves of zero Euler characteristic. 
 \end{cor}  
 \begin{proof}
      We can choose $K_{\F} = C$ by the first paragraph of the proof of Proposition \ref{pro:dic_kf}. 
      Therefore, all leaves of $C$ have zero Euler characteristic by Proposition \ref{pro:zero}. 
      Moreover $C$ is a closed analytic set by Proposition \ref{pro:bad_set_ana}.
 \end{proof}  
 \subsection{Codimension $2$ foliations}
 \label{subsec:cod2}
 We follow the program in last subsection to identify possible obstructions to the periodic orbit conjecture for 
 codimension $2$ foliations. The next  result implies Theorem \ref{thm:main}.

 \begin{pro}
      \label{pro:main}
      Let $\mathcal{F}$ be a holomorphic compact foliation of codimension $2$ in a manifold $M$.
      Then there exists a $\mathcal{F}$-invariant compact analytic set $V$ of codimension at most $1$ that is v-bounded.
      Moreover, all leaves of $\mathcal{F}$ in $V$ have zero Euler characteristic if $M \not \in \mathcal{K}_{\F, b}$. 
      Given a connected component $C$ of $\mathcal{B}_{\F}$, we can choose $V \subset C$.
 \end{pro}  
 \begin{proof}
      We can assume $M \not \in \mathcal{K}_{\F, b}$ since otherwise we define  $V=M$.
      The continuum $K_{\F}$ is contained  in a $\F$-invariant v-bounded analytic subset $Z$ of $M$ by Remark \ref{rem:cont_in_ana}.
      Consider the set $\mathcal{S}$ consisting of the leaves $\la{}$ in $Z$ such that either $Z$ is singular at $\la{}$ or
      the holonomy group $\mathcal{H}_{\F_{Z}, \la{}}$ is non-trivial. Since $Z/\F$ has pure dimension $1$, 
      the set $\mathcal{S}$ is a finite union of leaves contained in $K_{\F}$
      (here we can consider that $Z$ is contained in a small neighborhood of $K_{\F}$).
      In every irreducible component $X$ of $Z$, we have that 
      \begin{equation}
      \label{equ:fh}
      {\bf z} \mapsto   |\mathcal{H}_{\mathcal{F},\la{{\bf z}}} :{(\mathcal{H}_{\mathcal{F},\la{{\bf z}}})}_0|  
      \end{equation}
      is constant  in    $X  \setminus \mathcal{S}$.
      Therefore, the function \eqref{equ:fh} takes finitely many values in   $Z$. 
      So, there exists a family  ${(m_{\bf z})}_{{\bf z} \in Z}$ of positive integer numbers such that 
      \[      {\bf z} \mapsto  m_{\bf z} |\mathcal{H}_{\mathcal{F},\la{{\bf z}}} :{(\mathcal{H}_{\mathcal{F},\la{{\bf z}}})}_0|  \]
      is constant in $Z$. Clearly ${\bf z} \to m_{\bf z}$ is constant on leaves and the family ${(m_{\bf z})}_{{\bf z} \in Z}$ 
      takes finitely many values. 
      Our goal is building a smooth transverse section $T$ that is properly embedded in a neighborhood of $Z$ and satisfies
      $\sharp (\la{\bf z} \cap  T) = m_{\bf z}$ for ${\bf z} \in Z$.

      Consider a leaf $\la{} \subset \mathcal{S}$ and points ${\bf z}_{\la{},1}, \hdots, {\bf z}_{\la{}, m_{\la{}}} \in \la{}$, where 
      $m_{\la{}} = m_{{\bf z}_{\la{}, 1}}$.
      Let us fix coordinates $(z_1,\hdots, z_n)$ in a neighborhood of ${\bf z}_{\la{},j}$ and centered at ${\bf z}_{\la{},j}$, for $1 \leq j \leq m_{\la{}} $,
      such that $\F$ is given by the levels of $(z_1,z_2)$. 
      We define  $T_{\la{}, j}$ as the set that in this coordinates is the product of a small open  ball centered at ${\bf 0}$
      in $\C^{2}$ and $\{ {\bf 0} \} \subset \C^{n-2}$. The transverse section is a totally geodesic submanifold for
      the Riemannian metric $\sum_{k=1}^{n} d z_k \otimes d \overline{z}_k$.
      By contruction, $(\cup_{j=1}^{m_{\la{}}} T_{\la{}, j}) \cap \la{\bf z}$ has cardinal $m_{\bf z}$ for any 
      ${\bf z} \in Z$ in a neighborhood of $\la{}$. 
      
      Suppose, aiming at a contradiction, that $Z$ does not contain a compact irreducible component contained in $K_{\F}$. 
      Then $Z$ does not contain any compact irreducible component up to consider $Z$ in a smaller neighborhood of $K_{\F}$. 
      So the leaf space of every irreducible component of $Z$ is homotopic to a one dimensional graph. 
      As a consequence, we can extend the multi-section 
      $\la{}' \to (\cup_{\la{} \subset \mathcal{S}, \, 1 \leq j \leq m_{\la{}}} T_{\la{}, j}) \cap \la{}'$ from a neighborhood of $\mathcal{S}$
      in $Z$ to $Z$. Now, define a Riemannian metric in $M$ that coincides with the already introduced in the neighborhood of the 
      points $z_{\la{},j}$, for $\la{} \subset \mathcal{S}$ and $1 \leq j \leq m_{\la{}}$.
      Consider a small open $\F$-invariant neighborhood $U$ of $\mathcal{S}$ in $Z$ and the image $T_{reg}$ of $({\bf z}, u) \mapsto \mathrm{exp}_{\bf z} (u)$,
      where ${\bf z}$ varies in the multisection over  $Z \setminus \overline{U}$ and $u$ varies in the vectors of the normal space $N_{\bf z} Z$
      with norm $||u||<\epsilon$ (for some $\epsilon>0$ small).
      The totally geodesic nature of every  $T_{\la{}, j}$
      implies that the image of the ball of center $0$ and radius $\epsilon>0$ in  $N_{\bf z} Z$ is contained in 
      $\cup_{\la{} \subset \mathcal{S}, \, 1 \leq j \leq m_{\la{}}} T_{\la{}, j}$ for some $\epsilon>0$ sufficiently small and 
      any ${\bf z}$ in the multisection in a neighborhood of $\partial U$.
      Thus the union of a neighborhood of   $\overline{U}$ in $\cup_{\la{} \subset \mathcal{S}, \, 1 \leq j \leq m_{\la{}}} T_{\la{}, j}$ and $T_{reg}$
      is the desired transverse section $T$.
   
      Given a small neighborhood $\mathcal{U}$ of $K_{\F}$ (with real analytic boundary), we have that    
      \[   {\bf z} \mapsto \sharp (\la{\bf z} \cap T)  |\mathcal{H}_{\mathcal{F},\la{{\bf z}}} :{(\mathcal{H}_{\mathcal{F},\la{{\bf z}}})}_0|   \]
      is constant in any class $\pa{\overline{\mathcal{U}}, \la{}}$. In particular $  {\bf z} \mapsto \sharp (\la{\bf z} \cap T)$
      is bounded in $\pa{\overline{\mathcal{U}}, \la{}}$ and then $\pa{\overline{\mathcal{U}}, \la{}}$ is v-bounded
      contradicting Lemmas \ref{lem:moving_u} and  \ref{lem:moving_b}. 
      An equivalent argument is obtained by considering the Poincar\'{e} dual of $T$, i.e. the Thom class $\omega$ of the normal fiber bundle of $T$ 
      (that can be represented as a class in $M$ because of the tubular neighborhood theorem). 
      If $\omega$ is defined in a neighborhood of $\overline{\mathcal{U}}$, 
      we obtain $\int_{\la{}} \omega = \sharp (\la{} \cap T) \geq 1$ for any leaf $\la{} \subset \overline{\mathcal{U}}$ and thus
      we can use the reasoning for forms in Proposition \ref{pro:zero}. This completes the proof of  
      $K_{\F}$ containing a $\F$-invariant compact analytic set of dimension higher than $\dim(\F)$.
      
      The other properties are a consequence of Proposition \ref{pro:zero}.    
 \end{proof}
 
  {\it Declaration of Generative AI and AI-assisted technologies in the writing process}.
 During the preparation of this work the author used Gemini 4.0 Hydrogen and 4.0 Neon in order to consult bibliography references,
 results already in the literature and examples related to the topic (that did not make it into the paper). 
 The results, proofs and writing of the paper are due to the author, who takes full responsibility for the content of the publication.

\bibliographystyle{alpha}		
\bibliography{rendu}

\end{document}